\documentclass[11pt]{article}

\usepackage[margin=1in]{geometry}
\usepackage{amsmath,amssymb,amsthm,mathtools}
\usepackage{graphicx}
\usepackage{xcolor}
\usepackage{booktabs,array,multirow}
\usepackage{siunitx}
\usepackage{enumitem}
\usepackage{tikz}
\usepackage{placeins}
\usepackage{capt-of}
\usepackage{float}
\usepackage{algorithm}
\usepackage{dashrule}
\usepackage[hidelinks]{hyperref}
\usepackage[nameinlink,noabbrev,capitalize]{cleveref}

\usetikzlibrary{arrows.meta,positioning,calc,decorations.pathreplacing}

\definecolor{mrbtblue}{HTML}{4C72B0}
\definecolor{mrbtorange}{HTML}{DD8452}
\definecolor{mrbtgreen}{HTML}{55A868}
\definecolor{mrbtpurple}{HTML}{8172B2}
\definecolor{mrbtgray}{HTML}{F7F7F7}

\newcommand{\safeincludegraphics}[2][]{%
  \IfFileExists{#2}{\includegraphics[#1]{#2}}{%
  \fbox{\begin{minipage}[c][0.20\textheight][c]{0.85\linewidth}
  \centering Missing figure file: \texttt{\detokenize{#2}}
  \end{minipage}}}}

\theoremstyle{plain}
\newtheorem{theorem}{Theorem}[section]
\newtheorem{lemma}[theorem]{Lemma}
\newtheorem{proposition}[theorem]{Proposition}
\newtheorem{corollary}[theorem]{Corollary}

\theoremstyle{definition}
\newtheorem{definition}[theorem]{Definition}
\theoremstyle{remark}
\newtheorem{remark}[theorem]{Remark}

\numberwithin{equation}{section}

\crefname{assumption}{Assumption}{Assumptions}
\crefname{example}{Example}{Examples}
\crefname{remark}{Remark}{Remarks}
\crefname{algorithm}{Algorithm}{Algorithms}

\newcommand{\email}[1]{\href{mailto:#1}{\texttt{#1}}}
\newenvironment{keywords}{\par\medskip\noindent\textbf{Keywords.}\ }{\par}
\newenvironment{MSCcodes}{\par\smallskip\noindent\textbf{MSC codes.}\ }{\par}

\DeclareMathOperator{\diag}{diag}                    
\newcommand{\dd}{\,\mathrm{d}}                        

\newcommand{\meshcells}{\mathcal{C}}                 
\newcommand{\meshcellsph}{\meshcells_{\mathrm{ph}}}  
\newcommand{\meshfaces}{\mathcal{E}}                 
\newcommand{\meshfacesor}{\mathcal{E}^{\rightarrow}} 
\newcommand{\meshneighborhood}[1]{\mathcal{N}_{#1}}   
\newcommand{\realnumbers}{\mathbb{R}}                
\newcommand{\onesvector}{\mathbf{1}}                 
\newcommand{\convexset}{\mathcal{K}}                 

\newcommand{\R}{\realnumbers}                        
\newcommand{\one}{\onesvector}                       

\newcommand{\massmat}{M}                             
\newcommand{\incidencemat}{B}                        
\newcommand{\statevec}{u}                            
\newcommand{\fluxop}{G}                              

\newcommand{\cellmass}[1]{m_{#1}}                    
\newcommand{\cellporosity}[1]{\phi_{#1}}              
\newcommand{\cellstate}[1]{u_{#1}}                   

\newcommand{\BT}{\mathsf{BT}}                        
\newcommand{\GMRK}{\mathsf{GMRK}}                    
\newcommand{\FE}{\mathsf{FE}}                        

\newcommand{\macrointerval}{\Delta T}                     
\newcommand{\dtlocalFE}[1]{\delta t_{#1}^{\mathsf{FE}}}  
\newcommand{\stageslocal}[1]{s_{#1}}                      
\newcommand{\stagesmaster}{S_*}                           
\newcommand{\dyadiclevel}[1]{L_{#1}}                      
\newcommand{\dyadicmaxlevel}{L_{\star}}                   

\newcommand{\dt}{\delta t}                           

\newcommand{\cellstateatstage}[2]{u_{#1}^{(#2)}}         
\newcommand{\tableaucoeff}[3]{a_{#1#2}^{(#3)}}            
\newcommand{\tableauweight}[2]{b_{#1}^{(#2)}}            

\newcommand{\macrointegratedflux}{F^{n\to n+1}}           

\newcommand{\activesetlocal}[1]{\mathcal{M}_{#1}}        

\title{Graph Multirate Runge Kutta for Scalar Conservation Laws}
\author{%
Brea Swartwood\thanks{Institute of Computational and Mathematical Engineering (ICME), Stanford University, Stanford, CA 94305 (\email{brea7@stanford.edu}).}%
\and Omar Duran\thanks{Department of Energy Science and Engineering, Stanford University, Stanford, CA 94305 (\email{oduran@stanford.edu}).}%
\and Hamdi Tchelepi\thanks{Department of Energy Science and Engineering, Stanford University, Stanford, CA 94305 (\email{tchelepi@stanford.edu}).}%
}
\date{}
\renewcommand{\stagesmaster}{s_\star}

\begin{document}
\maketitle

\begin{abstract}
We formulate conservative local time stepping for finite volume discretizations of conservation laws on a graph as an explicit sparse block Runge Kutta method, the Graph Multirate Runge Kutta ($\GMRK$) method. Each cell advances with forward Euler substeps whose number is an integer power of a base $m\ge 2$, all substeps are rows of one multirate Butcher tableau (MRBT), and each face flux is weighted by the substep of the finer of its two cells. The coefficients are indexed by cell and face and depend only on the refinement levels. A macro step consists of flux evaluations and products of state independent sparse matrices with vectors, and for linear transport it is a single affine map. For $m=2$, the method coincides with adaptive conservative time integration ($\mathsf{ACTI}$). Among flux form methods, conservation holds for arbitrary stage fluxes if and only if the two cells of each face share its weights. Mass is conserved for every distribution of refinement levels, and a discrete maximum principle holds under the local forward Euler limit of each cell. The analysis is restricted only to first order discretizations in space and time. Numerical experiments confirm the algebraic form against its implementation to machine precision, and conservation and the maximum principle on heterogeneous transport problems, with up to three orders of magnitude fewer cell updates than a single rate method.
\end{abstract}



\section{Introduction}
\label{sec:introduction}

Hyperbolic partial differential equations govern complex wave propagation and transport phenomena, ranging from compressible gas dynamics and shallow water flows to transport in porous media \cite{LeVeque2002}. Explicit finite volume schemes are a standard choice for approximating these conservation laws, but their time step is bounded by a stability condition in every cell. In particular, in strongly heterogeneous media, such as the SPE10 model with a permeability contrast of $10^7$ \cite{Christie2001}, the most restrictive conditions arise in few cells, near wells, in high permeability channels and highly conductive fractures, so a single global step is much smaller than the step admissible in most of the domain.

The primitive of local time stepping is to advance each cell with its own time step, while preserving conservation. At a face between cells with different time steps, mass is conserved only if both sides exchange the same flux. Osher and Sanders \cite{OsherSanders1983} linked arbitrarily spatial regions with locally varying time increments, establishing a discrete maximum principle and entropy convergence under a local CFL condition in one dimension. From an algorithmic perspective, interface flux corrections lead to analogous conservation properties on grid hierarchies in two dimensions \cite{BergerColella1989}. Dawson and Kirby \cite{DawsonKirby2001} incorporated slope-limited high resolution corrections and a second order total variation diminishing (TVD) step, with $L^\infty$ stability under a local CFL condition, in one dimension and two rates. Closest to this work are the multirate partitioned Runge-Kutta methods developed by Constantinescu and Sandu \cite{ConstantinescuSandu2007}, which generalized Kirby's local forward Euler scheme \cite{Kirby2003} to second-order accuracy with proven conservation, maximum principle preservation, and total variation boundedness under local CFL conditions. Furthermore, they extended the approach to nested multilevel partitions, whose buffer regions keep fast and slow subdomains from sharing an interface.

Spatially partitioned embedded Runge-Kutta (SPERK) methods \cite{Ketcheson2013} also conserve mass by partitioning the fluxes rather than the ordinary differential equations, though they evaluate every stage across the entire domain; conservation and monotonicity are central design criteria for such multirate and partitioned explicit schemes \cite{HundsdorferMozartovaSavcenco2013}. Generalized additive Runge-Kutta (GARK) methods \cite{SanduGunther2015} and their multirate extensions \cite{GuntherSandu2016} provide comprehensive order conditions, stability analyses, and block families for slow-fast splittings, but they are not indexed by the faces of a mesh where local conservation and monotonicity properties are enforced. More recently, multirate nonlinearly partitioned Runge-Kutta methods~\cite{BuvoliTranSouthworth2026} target general nonlinear operator splittings and linear IMEX stability rather than graph partitionings, discrete mass conservation, and maximum principles.

Adaptive conservative time integration ($\mathsf{ACTI}$) \cite{Jenny2020} assigns each cell a dyadic level, integrates each face with the finer of its two cells' steps, and stores them on the faces until the coarser cell applies them. It is conservative by construction and extends to implicit and multiphase formulations \cite{Hasanzade2024,HasanzadeTominTchelepi2025}. The same interface flux accumulation drives the discrete event formulation of Bremer et al.~\cite{Bremer2022}, who dynamically adapt power-of-two timestep levels at run time and prove a maximum principle and TVD stability for first-order finite volumes in one dimension; on general graphs, where total variation has no canonical analogue, the maximum principle takes its place. However, such procedural formulations are stated as algorithms rather than tableau-based time integrators, precluding direct Runge--Kutta analysis.

The Graph Multirate Runge Kutta ($\GMRK$) method extends these lines of work in four respects.
\begin{enumerate}[label=(\roman*),leftmargin=2.2em,itemsep=2pt]
    \item Butcher tableaux for local time stepping are known for nested fast slow hierarchies in one dimension \cite{ConstantinescuSandu2007}, for partitions into an arbitrary number of regions \cite{HundsdorferKetchesonSavostianov2015}, and with weight vectors indexed by the faces of a one dimensional mesh \cite{Ketcheson2013}; for two levels and $m=2$ the tableau of \cref{def:MRBT-general} reduces to \cite[(3.1)]{HundsdorferKetchesonSavostianov2015}, and none of these gives a closed form for an arbitrary distribution of levels. We formulate local time stepping conservatively on general graph discretizations with arbitrary polyhedral connectivity (\cref{sec:main-ideas}), for every integer base $m\ge 2$ and every distribution of levels with no spatial nesting, no buffer regions, and no bound on level jumps across a face. We collect all substeps into a single closed-form multirate Butcher tableau whose coefficients are indexed by cell–face pairs and depend exclusively on the refinement levels, placing the resulting method firmly within the GARK framework, whose coupling conditions also show that second order is not reachable inside the class (\cref{rem:gark-second-order}).
    \item Flux accumulation on the faces computes this map, and for $m=2$, a two-point flux and cell-local sources, it mathematically coincides with adaptive conservative time integration ($\mathsf{ACTI}$). A macro step is a sequence of products of state independent sparse matrices with vectors and runs as one pre-sorted pass over the MRBT rows, without run time decisions; for $m=2$ such a loop appears in \cite[Section~2.5]{Hasanzade2024}.
    \item Shared weights are known to suffice for conservation \cite{OsherSanders1983,DawsonKirby2001,ConstantinescuSandu2007,HundsdorferKetchesonSavostianov2015}, and a local CFL condition for monotonicity in fast--slow partitions \cite{DawsonKirby2001,ConstantinescuSandu2007}; in one dimension, Bremer et al.~\cite{Bremer2022} prove a maximum principle under a condition that is already purely per cell, along an event trace with arbitrary update times and no nesting of the local steps. We observe that sharing the weights of a face is also necessary among flux form methods, at arbitrary stage fluxes, a direction left open by the sufficiency criterion of \cite{HundsdorferKetchesonSavostianov2015}; that mass is then conserved for every distribution of levels; and that a local, cell-wise forward Euler condition is sufficient to guarantee a discrete maximum principle on a graph of any dimension, for arbitrary bases and level distribution, at the price of the nesting that \cite{Bremer2022} does not need. For linear transport, the macro step is an affine map with nonnegative coefficients.
    \item We demonstrate that GMRK applies effectively to large-scale, highly heterogeneous porous media problems in 1D, 2D and 3D. By formulating the algorithm as a sequence of structured matrix-vector operations, we provide a unified parallel implementation strategy that executes on both multi-core CPUs and GPUs, successfully simulating full-scale industrial models such as the SPE10 benchmark and a complex fractured media.
\end{enumerate}

The remainder of this paper is organized as follows. \Cref{sec:main-ideas} establishes the finite volume framework for conservation laws on general graph discretizations. \Cref{sec:mrbt-time-stepping} introduces the multirate Butcher tableau, defines the algebraic structure of the method, and proves exact mass conservation. \Cref{sec:dyadic-layout} presents the face-flux accumulation algorithm, establishing its mathematical equivalence to ACTI and formulating the macro step as a sequence of sparse matrix-vector products. \Cref{sec:rk-ssp} derives the discrete maximum principle under local forward Euler conditions. Finally, \Cref{sec:numerics} validates the numerical method against analytical solutions and benchmarks, including 1D and 2D test cases, the full 3D SPE10 model, and a fractured porous medium, employing multi-core CPU and GPU architectures.

\section{Finite volumes on a graph}
\label{sec:main-ideas}
We consider a mesh whose cells are the nodes of a graph and whose faces are its edges.

\subsection{The mesh as a graph}
\label{subsec:mesh-graph}

Let $\meshcells$ be the set of nodes of the graph (the control volumes $\Omega_I$ of a finite volume mesh, together with an absorbing sink node when outflow boundaries are present) and $\meshfaces$ the set of faces (interior faces $\Gamma_{IJ}=\partial\Omega_I\cap\partial\Omega_J$ and outflow boundary faces connecting boundary cells to the sink). Each face is assigned an arbitrary orientation $e=(I\to J)$, and the collection of all oriented faces is denoted by $\meshfacesor$. The incidence matrix $\incidencemat\in\realnumbers^{|\meshcells|\times|\meshfacesor|}$ represents these orientations,
\begin{equation}\label{eq:incidence-kernel}
    \incidencemat_{I,e} = \begin{cases}
    +1, & \text{if } e = (I\to K), \\
    -1, & \text{if } e = (K\to I), \\
    0, & \text{otherwise,}
    \end{cases}
\end{equation}
Since every column of $\incidencemat$ contains exactly one $+1$ and one $-1$, it satisfies
\begin{equation}\label{eq:sum-zero}
\mathbf{1}^\top \incidencemat = \mathbf{0}^\top.
\end{equation}
All conservation statements in this paper are consequences of this identity. Following standard finite volume boundary treatments \cite[Chapter 7]{LeVeque2002}, when outflow boundaries are present, $\meshcells$ and $\meshfacesor$ include a boundary ghost node (an absorbing sink) and its connecting boundary faces. We denote the physical cells by $\mathcal{C}_{ph}$, defined as $\meshcells$ excluding ghost nodes. In the absence of outflow boundaries, $\mathcal{C}_{ph}$ coincides with $\meshcells$, and all spatial bounds, norms, and cell counts below refer to $\mathcal{C}_{ph}$.

The storage of the cells is collected in the diagonal matrix $\massmat=\diag(\cellmass{I})$, with $\cellmass{I}=|\Omega_I|$ for scalar transport and $\cellmass{I}=\cellporosity{I}|\Omega_I|$ representing the pore volume for flow in porous media. The unknowns are the cell averages $\statevec=(\cellstate{I})_{I\in\meshcells}$, and $\meshneighborhood{I}$ denotes the set of cells sharing a face with $I$, counted once per shared face.

\subsection{Fluxes on the graph}
\label{subsec:graphode}

The numerical flux maps the cell values to one integrated flux per oriented face,
\begin{equation}\label{eq:G-def}
    \bigl(\fluxop(\statevec)\bigr)_{e=(I\to J)} := \int_{\Gamma_{IJ}} \widehat f(\cellstate{I},\cellstate{J};n_{I\to J})\,\dd S,
\end{equation}
where $n_{I\to J}$ is the unit normal from $I$ to $J$. Including a mass source term $Q$ representing wells, the semi-discrete finite volume scheme reads
\begin{equation}\label{eq:graph-ode}
    \massmat\,\statevec'(t) = -\incidencemat\,\fluxop(\statevec(t)) + Q(\statevec(t)).
\end{equation}
The semi-discrete rate of change is given by $\mathcal{L}(u) := M^{-1}(-BG(u)+Q(u))$, with its component for any cell $I$ expressed as
\begin{equation}\label{eq:cell-rhs}
    \mathcal{L}_I(u) = -\frac{1}{m_I} \left( B G(u) - Q(u) \right)_I.
\end{equation}
Integration over $[t^n,t^{n+1}]$ yields
\begin{equation}\label{eq:fv-integrated-update}
    \massmat\statevec^{n+1} = \massmat\statevec^n - \incidencemat\macrointegratedflux + \int_{t^n}^{t^{n+1}} Q\,\dd t,
    \qquad
    \bigl(\macrointegratedflux\bigr)_e := \int_{t^n}^{t^{n+1}} \bigl(\fluxop(\statevec(t))\bigr)_e\,\dd t .
\end{equation}
By \eqref{eq:sum-zero}, face fluxes cancel in $\one^T\massmat\statevec$ irrespective of their values. Consequently, any time integrator updates cells through a single integrated flux per face with opposite signs to adjacent cells, preserving mass exactly. A property shared by the multirate method in \cref{sec:mrbt-time-stepping}.

\subsection{Two-phase transport}
\label{subsec:physics}

The principal application is the transport of a water saturation $S$ through a porous medium modeled by system \eqref{eq:graph-ode} with $\cellmass{I}=\cellporosity{I}|\Omega_I|$. The flow is driven by a total Darcy velocity field obtained from a conservative elliptic pressure solve. With phase mobilities $\lambda_\alpha(S)=k_{r\alpha}(S)/\mu_\alpha$, fractional flow $f_w(S)=\lambda_w(S)/(\lambda_w(S)+\lambda_o(S))$, and total face flux $U_{I\to J}$, single-point upstream weighting defines the flux as
\begin{equation}\label{eq:wetting-flux}
    \bigl(\fluxop(S)\bigr)_{e=(I\to J)} = f_w\bigl(S_{I\to J}^{\mathrm{up}}\bigr)U_{I\to J}, \qquad S_{I\to J}^{\mathrm{up}} = \begin{cases} S_I, & U_{I\to J}\ge 0, \\ S_J, & U_{I\to J} < 0, \end{cases}
\end{equation}
while wells contribute $Q_{w,I} = f_{w,\mathrm{inj},I}\,q_{\mathrm{inj},I} - f_w(S_I)\,q_{\mathrm{prod},I}$. A passive tracer corresponds to the special case $f_w(S)=S$.

\subsection{Monotone fluxes and the maximum principle}
\label{subsec:local-monotonicity}

A two-point numerical flux $\widehat f(u_L,u_R;n)$ is consistent if $\widehat f(u,u;n) = f(u)\cdot n$, conservative if $\widehat f(u_R,u_L;-n) = -\widehat f(u_L,u_R;n)$, and monotone if it is nondecreasing in $u_L$ and nonincreasing in $u_R$ \cite{Osher1984}. For a fixed total velocity, the upstream flux \eqref{eq:wetting-flux} satisfies all three properties since $f_w$ is nondecreasing. When $\widehat f$ is also locally Lipschitz in its first two arguments, the semi-discrete rate of change \eqref{eq:cell-rhs} admits the following representation.

\begin{proposition}\label{prop:flux-decomposition}
Let $\widehat f$ be consistent, conservative, monotone, and locally Lipschitz in its first two arguments. Then for every cell $I$,
\begin{align}\label{eq:flux-decomp-canonical}
    -\frac{1}{\cellmass{I}}
    \Bigl( \incidencemat \fluxop(\statevec)
         - \incidencemat \fluxop(\cellstate{I}\one) \Bigr)_I
    &= \sum_{J \in \meshneighborhood{I}}
      \alpha_{IJ}(\statevec) \bigl( \cellstate{J} - \cellstate{I} \bigr), \\
    \label{eq:flux-decomp-coeffs}
    \alpha_{IJ}(\statevec)
    &= -\frac{|\Gamma_{IJ}|}{\cellmass{I}} \int_0^1
      \frac{\partial \widehat f}{\partial u_R}
      \bigl( \cellstate{I},\, \cellstate{I} + \theta(\cellstate{J} - \cellstate{I});\, n_{I \to J} \bigr)
      \dd\theta \ge 0.
\end{align}
\end{proposition}

\begin{proof}
By conservativity, $(\incidencemat\fluxop(\statevec))_I = \sum_{J\in\meshneighborhood{I}} |\Gamma_{IJ}|\,\widehat f(\cellstate{I},\cellstate{J};n_{I\to J})$, and evaluating at the constant state $\cellstate{I}\one$ gives $(\incidencemat\fluxop(\cellstate{I}\one))_I = \sum_{J\in\meshneighborhood{I}} |\Gamma_{IJ}|\,\widehat f(\cellstate{I},\cellstate{I};n_{I\to J})$. Applying the Fundamental Theorem of Calculus for locally Lipschitz functions to the almost everywhere derivative yields $\widehat f(\cellstate{I},\cellstate{J};n_{I\to J}) - \widehat f(\cellstate{I},\cellstate{I};n_{I\to J}) = (\cellstate{J}-\cellstate{I})\int_0^1 \frac{\partial\widehat f}{\partial u_R}\bigl(\cellstate{I},\cellstate{I}+\theta(\cellstate{J}-\cellstate{I});n_{I\to J}\bigr)\dd\theta$. Multiplying by $-1/\cellmass{I}$ gives \eqref{eq:flux-decomp-canonical}--\eqref{eq:flux-decomp-coeffs}, with $\alpha_{IJ}\ge 0$ since $\partial\widehat f/\partial u_R\le 0$ almost everywhere.
\end{proof}

Throughout the remainder of the paper, $\widehat f$ satisfies the hypotheses of \cref{prop:flux-decomposition}, and $\partial\widehat f/\partial u_R=0$ on faces joining a cell to the ghost node.

The coefficients $\alpha_{IJ}$ depend only on $\cellstate{I}$ and $\cellstate{J}$. Because the velocity field is consistent with the sources (mass injection) and sinks (mass production), so that a constant state $c$ leaves cell $I\in\meshcellsph$ at the net rate $(\incidencemat\fluxop(c\one))_I = f_w(c)\,(q_{\mathrm{inj},I}-q_{\mathrm{prod},I})$. Adding the source $Q_I = q_{\mathrm{inj},I}f_w(c_{\mathrm{inj}}) - q_{\mathrm{prod},I}f_w(\cellstate{I})$, the production terms cancel and by the Mean Value Theorem,
\begin{equation}\label{eq:rhs-decomp}
    \frac{1}{\cellmass{I}}\bigl(-\incidencemat\fluxop(\statevec) + Q\bigr)_I = \sum_{J \in \meshneighborhood{I}} \alpha_{IJ}(\statevec)\bigl(\cellstate{J}-\cellstate{I}\bigr) + \alpha_{\mathrm{inj},I}(\statevec)\bigl(c_{\mathrm{inj}}-\cellstate{I}\bigr),
\end{equation}
where $\alpha_{\mathrm{inj},I}(\statevec) := \frac{q_{\mathrm{inj},I} f_w'(\xi_I)}{\cellmass{I}} \ge 0$ with $\xi_I$ between $\cellstate{I}$ and $c_{\mathrm{inj}}$. Define the state bounds $\underline u := \min\{\min_{K\in\meshcellsph}\cellstate{K}^n, c_{\mathrm{inj}}\}$ and $\overline u := \max\{\max_{K\in\meshcellsph}\cellstate{K}^n, c_{\mathrm{inj}}\}$. If $|\partial\widehat f/\partial u_R|\le\lambda_{IJ}$ on $[\underline u,\overline u]^2$, then $\alpha_{IJ}\le \lambda_{IJ}|\Gamma_{IJ}|/\cellmass{I}$. With $L_{f_w} := \sup_{[\underline u,\overline u]} |f_w'|$, we define the forward Euler limit of cell $I$ as
\begin{equation}\label{eq:local-fe-limit}
    \dtlocalFE{I} := \Bigl(\sum_{J\in\meshneighborhood{I}} \frac{\lambda_{IJ}|\Gamma_{IJ}|}{\cellmass{I}} + \frac{L_{f_w} q_{\mathrm{inj},I}}{\cellmass{I}}\Bigr)^{-1},
\end{equation}
which includes the injection rate when the cell carries an injector.

\begin{lemma}\label{lem:convex-combo}
Let $\delta t\le\dtlocalFE{I}$. Then one forward Euler step of cell $I\in\meshcellsph$ is a convex combination of $\cellstate{I}^n$, its neighbours and the injected state; in particular
\begin{equation}\label{eq:dmp-fe}
    \underline u \le \cellstate{I}^{n+1} \le \overline u .
\end{equation}
\end{lemma}

\begin{proof}
By \eqref{eq:rhs-decomp}, $\cellstate{I}^{n+1} = \bigl(1-\delta t\sum_J\alpha_{IJ} - \delta t\,\alpha_{\mathrm{inj},I}\bigr)\cellstate{I}^n + \delta t\sum_J\alpha_{IJ}\cellstate{J}^n + \delta t\,\alpha_{\mathrm{inj},I}\,c_{\mathrm{inj}}$. The weights sum to one, and they are nonnegative when $\delta t\le\dtlocalFE{I}$ since $\alpha_{\mathrm{inj},I}\le L_{f_w}q_{\mathrm{inj},I}/\cellmass{I}$. Since $\alpha_{I,\mathrm{sink}}=0$ and $\cellstate{I}^n, \cellstate{J}^n, c_{\mathrm{inj}} \in [\underline u,\overline u]$, \eqref{eq:dmp-fe} holds.
\end{proof}

\begin{remark}[Other discretizations]\label{rem:scope-graph}
The constructions require only the incidence matrix $\incidencemat$, a positive diagonal storage matrix $\massmat$, and one flux per face. Consequently, TPFA and multipoint flux schemes \cite{Aavatsmark2002}, Raviart-Thomas mixed elements \cite{RaviartThomas1977}, mimetic finite differences \cite{BrezziLipnikovSimoncini2005}, and mixed virtual elements \cite{BeiraoBrezziMariniRusso2016} apply directly. Furthermore, the graph form extends to nodal unknowns via first-order continuous $\mathbb{P}_1$ methods with graph viscosity \cite{GuermondPopov2016,Ern2022} using lumped masses, where all results apply with nodes replacing cells for $d_{ij}\ge\max_u|f'(u)\cdot c_{ij}|$.
\end{remark}

\section{The multirate tableau}
\label{sec:mrbt-time-stepping}
Letting each cell take its own step, we collect the resulting forward Euler substeps into one multirate Butcher tableau indexed by cell--face pairs.

\subsection{Substeps of a single cell}
\label{subsec:integer-rk}

Only forward Euler substeps are used, so the scheme is first order in time (\cref{cor:first-order}). Suppose cell $i$ partitions the macro step $\macrointerval$ into $\stageslocal{i}$ uniform substeps; the resulting recurrence is an explicit Runge--Kutta method.

\begin{lemma}\label{lem:integer-tableau}
Repeating $\stageslocal{i}$ forward Euler steps of size $\macrointerval/\stageslocal{i}$ is the explicit Runge Kutta method $\BT(\stageslocal{i})$ with
\begin{equation}\label{eq:integer-tableau-coefficients}
    \tableaucoeff{q}{j}{i} = \begin{cases} 1/\stageslocal{i}, & 1 \le j < q \le \stageslocal{i}, \\ 0, & j \ge q, \end{cases} \qquad \tableauweight{q}{i} = \frac{1}{\stageslocal{i}}, \qquad \hat{c}^{(i)}_{q} = \frac{q-1}{\stageslocal{i}} .
\end{equation}
\end{lemma}

\begin{proof}
After $q-1$ substeps the state is $\cellstateatstage{i}{q} = \cellstate{i}^n + (\macrointerval/\stageslocal{i})\sum_{j<q}\mathcal{L}(\cellstateatstage{i}{j})$, the stage equation of an explicit Runge Kutta method with the coefficients above.
\end{proof}

We now let the number of substeps vary from cell to cell. Given an integer base $m\ge 2$, we assign each cell $i$ a refinement level $\dyadiclevel{i}\ge 0$, corresponding to $\stageslocal{i}=m^{\dyadiclevel{i}}$ local substeps of size $\dt_i=\macrointerval/m^{\dyadiclevel{i}}$. We set $\cellmass{\mathrm{sink}}=1$ and $\dyadiclevel{\mathrm{sink}}=0$ for ghost node, so it is updated only at the final stage to record the produced mass without affecting the physical cells.

Given a CFL parameter $\mathrm{CFL}\in(0,1]$ and the local forward Euler limit $\dtlocalFE{i}$ from \eqref{eq:local-fe-limit}, the level $\dyadiclevel{i}$ can be selected as the smallest nonnegative integer satisfying $\dt_i\le\mathrm{CFL}\cdot\dtlocalFE{i}$, namely
\begin{equation}\label{eq:dyadic-partition-rule}
    \dyadiclevel{i} = \max\Bigl(0,\;\Bigl\lceil \log_m \frac{\macrointerval}{\mathrm{CFL}\cdot\dtlocalFE{i}}\Bigr\rceil\Bigr),
\end{equation}
with macro time step $\macrointerval=\mathrm{CFL}\cdot\max_i\dtlocalFE{i}$, so that $\dyadiclevel{i}=0$ whenever all cells admit the same step. In \cref{sec:numerics}, we set $\mathrm{CFL}=0.9$; however, the theoretical analysis below holds for any assignment of levels $(\dyadiclevel{i})$ independently of \eqref{eq:dyadic-partition-rule}.

\subsection{The multirate Butcher tableau}
\label{subsec:mrbt-definition}

To embed the local substeps of all cells into a single tableau, we specify a global set of tableau rows, active row sets for each cell and face, and a quadrature weight for each face. First, let $\dyadicmaxlevel=\max_i\dyadiclevel{i}$ denote the maximum refinement level and $\stagesmaster=m^{\dyadicmaxlevel}$ the substep count of the finest cell. The finest substeps partition the macro interval $\macrointerval$ into $\stagesmaster$ uniform subintervals of length $\macrointerval/\stagesmaster$, indexed by the tableau rows $k=1,\dots,\stagesmaster$, such that every substep of every cell terminates at some row $k$. Second, cell $i$ completes a substep at each row in the active set
\begin{equation}\label{eq:active-rows}
    \activesetlocal{i} = \bigl\{\,1\le k\le\stagesmaster : k \equiv 0 \pmod{m^{\dyadicmaxlevel-\dyadiclevel{i}}}\bigr\},
\end{equation}
and retains its state on the remaining hold rows $\{1,\dots,\stagesmaster\}\setminus\activesetlocal{i}$. We denote by $\mathrm{last}_i(k)=\max\{j\in\activesetlocal{i}\cup\{0\} : j\le k\}$ the most recent active row of cell $i$ up to row $k$, and for any statement $\mathcal{S}$ that can be true or false, the bracketed notation $[\,\mathcal{S}\,]$ stands for $1$ if $\mathcal{S}$ is true and $0$ otherwise. Third, each face $e$ shared by cells $i$ and $i'$ is integrated at the finer level $\dyadiclevel{e}=\max(\dyadiclevel{i},\dyadiclevel{i'})$, with active set $\activesetlocal{e}$ defined as in \eqref{eq:active-rows} and quadrature weight
\begin{equation}\label{eq:face-weight}
    \omega_e = \frac{\macrointerval}{m^{\dyadiclevel{e}}} .
\end{equation}
Because all substep counts are integer powers of the common base $m$, the active sets are nested, satisfying $\activesetlocal{i}\subseteq\activesetlocal{e}$ whenever $e$ is a face of cell $i$.

\begin{definition}[Multirate Butcher tableau (MRBT)]\label{def:MRBT-general}
The $\GMRK$ step of base $m$ maps $\statevec^n$ to $\statevec^{n+1}=\statevec^{(\stagesmaster)}$, where $\statevec^{(0)}=\statevec^n$ and, for $k=1,\dots,\stagesmaster$,
\begin{equation}\label{eq:mrbt-projection-rule}
    \cellstateatstage{i}{k}
    = \cellstate{i}^n
    - \frac{1}{\cellmass{i}}\sum_{e} \incidencemat_{i,e} \sum_{j=1}^{\stagesmaster} A^{(i,e)}_{k,j}\,\mathbf{K}_e^{(j)}
    + \frac{1}{\cellmass{i}} \sum_{j=1}^{\stagesmaster} A^{(i,Q)}_{k,j}\, Q_i\bigl(\statevec^{(j-1)}\bigr),
\end{equation}
where $\mathbf{K}_e^{(j)}=\fluxop_e(\statevec^{(j-1)})$ for $j\in\activesetlocal{e}$, the wells are evaluated on the active rows of each cell, and
\begin{align}\label{eq:source-block}
    A^{(i,e)}_{k,j} &= \omega_e\,[\,j\in\activesetlocal{e}\,]\,[\,j\le \mathrm{last}_i(k)\,],
    \qquad
    A^{(i,Q)}_{k,j} = \dt_i\,[\,j\in\activesetlocal{i}\,]\,[\,j\le \mathrm{last}_i(k)\,],
    \\
    b^{(e)}_j &= A^{(i,e)}_{\stagesmaster,j} = \omega_e\,[\,j\in\activesetlocal{e}\,],
    \qquad
    c^{(i)}_k = \frac{\mathrm{last}_i(k)}{\stagesmaster},
    \nonumber
\end{align}
for $k,j=1,\dots,\stagesmaster$. The face weights $b^{(e)}$ and source/sink (wells) weights coincide with the final rows of $A^{(i,e)}$ (independently of which cell of $e$ is taken) and $A^{(i,Q)}$, respectively. Together, the blocks $A$, weights $b$, and abscissae $c^{(i)}$ form the multirate Butcher tableau $(A,b,c)$.
\end{definition}

Note two indexing conventions. First, the components of $\statevec^{(k)}$ correspond to different times: $\cellstateatstage{i}{k}$ is the value reached at the most recent update of cell $i$ at or before row $k$, at time $t^n+c^{(i)}_k\macrointerval$; on a hold row $\mathrm{last}_i(k)$ is unchanged, so $\cellstateatstage{i}{k}=\cellstateatstage{i}{k-1}$. Second, column $j$ of every block multiplies an evaluation at $\statevec^{(j-1)}$. In the classical indexing with stages $Y_q=\statevec^{(q-1)}$, the coefficient matrix is the shifted matrix $A_{q-1,j}$ and the abscissa of $Y_q$ is $c^{(i)}_{q-1}$, recovering $\hat{c}^{(i)}_q$ of \cref{lem:integer-tableau} in the single-rate case. Consequently, explicit triangularity in \eqref{eq:source-block} reads $j\le\mathrm{last}_i(k)$ rather than $j<k$, permitting nonzero diagonal entries $A^{(i,e)}_{k,k}$.

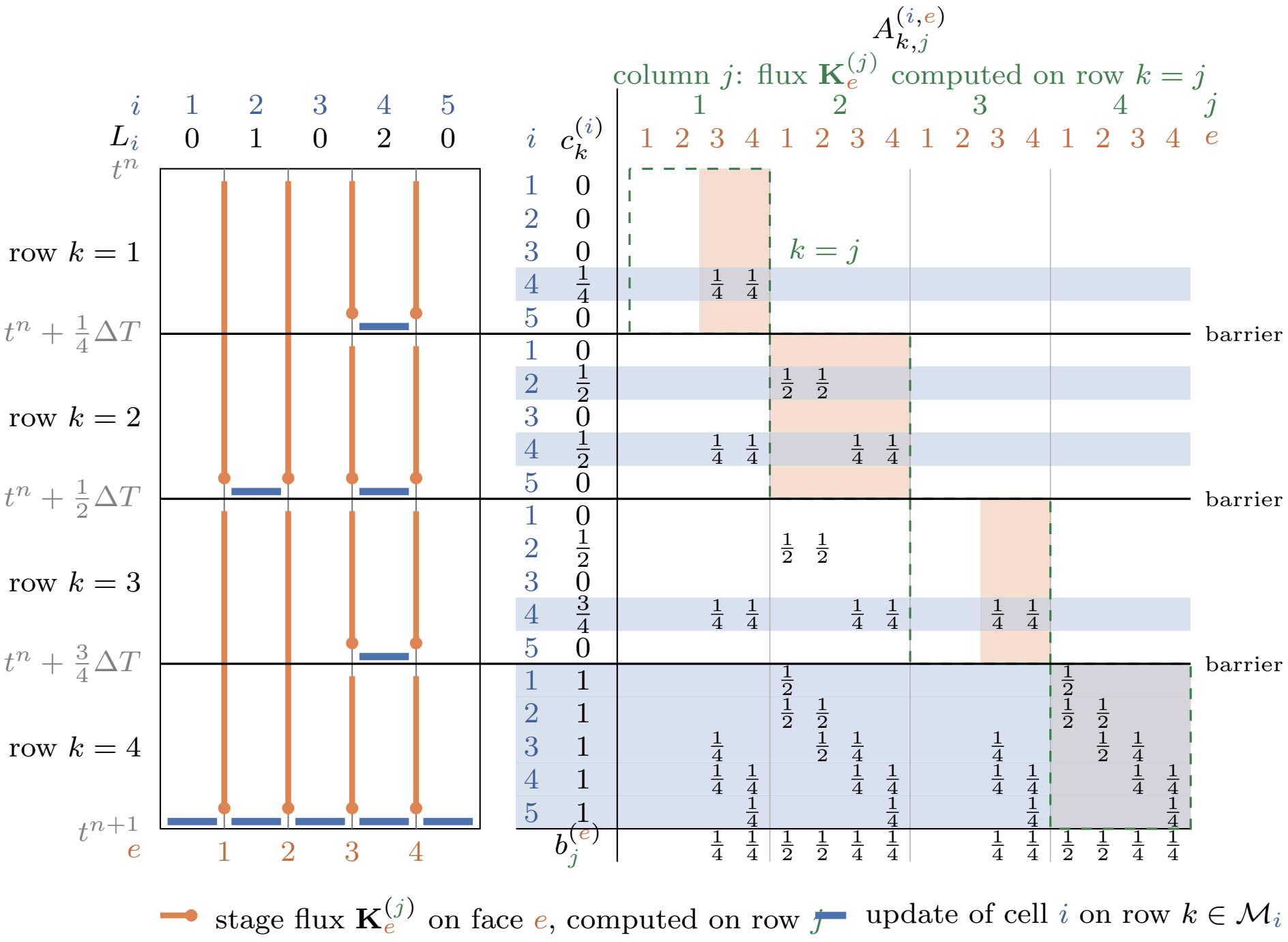
\begin{figure}[!htbp]
\centering
\begin{tikzpicture}[font=\scriptsize, x=1cm, y=1cm]
  \def\rh{0.32}            
  \pgfmathsetmacro{\R}{5*\rh}   
  \pgfmathsetmacro{\H}{4*\R}
  \def\w{0.62}             
  \def\X{4.55}             
  \def\cw{0.34}            
  \pgfmathsetmacro{\XE}{\X+16*\cw}
  \def\cells{1/0/4, 2/1/2, 3/0/4, 4/2/1, 5/0/4}
  \def\faces{1/1/2/2/{\tfrac12}, 2/2/3/2/{\tfrac12}, 3/3/4/1/{\tfrac14}, 4/4/5/1/{\tfrac14}}

  \colorlet{ci}{mrbtblue!85!black}
  \colorlet{ce}{mrbtorange!85!black}
  \colorlet{cj}{mrbtgreen!75!black}
  \def\Ii{\textcolor{ci}{i}}
  \def\Ee{\textcolor{ce}{e}}
  \def\Jj{\textcolor{cj}{j}}

  \foreach \i/\l/\d in \cells {
    \node[text=ci] at ({(\i-0.5)*\w},0.62) {$\i$};
    \node at ({(\i-0.5)*\w},0.3) {$\l$};
    \foreach \k in {1,...,4} {
      \pgfmathtruncatemacro{\on}{mod(\k,\d)==0}
      \ifnum\on=1
        \draw[mrbtblue, line width=2pt] ({(\i-1)*\w+0.07},{-\k*\R+0.07}) -- ({\i*\w-0.07},{-\k*\R+0.07});
      \fi
    }
  }
  \node[anchor=east] at (-0.05,0.62) {$\Ii$};
  \node[anchor=east] at (-0.05,0.3) {$L_{\Ii}$};
  \foreach \k in {1,2,3} { \draw[gray!50, line width=0.3pt] (0,{-\k*\R}) -- ({5*\w},{-\k*\R}); }
  \draw (0,0) rectangle ({5*\w},{-\H});
  \foreach \f/\a/\b/\d/\om in \faces {
    \draw[gray] ({\f*\w},0) -- ({\f*\w},{-\H});
    \node[text=ce] at ({\f*\w},{-\H-0.22}) {$\f$};
    \foreach \j in {1,...,4} {
      \pgfmathtruncatemacro{\on}{mod(\j,\d)==0}
      \ifnum\on=1
        \draw[mrbtorange, line width=1.6pt] ({\f*\w},{-(\j-\d)*\R-0.12}) -- ({\f*\w},{-\j*\R+0.2});
        \fill[mrbtorange] ({\f*\w},{-\j*\R+0.2}) circle (0.06);
      \fi
    }
  }
  \foreach \k/\t in {0/{t^n}, 1/{t^n+\tfrac14\macrointerval}, 2/{t^n+\tfrac12\macrointerval},
                     3/{t^n+\tfrac34\macrointerval}, 4/{t^{n+1}}} {
    \node[anchor=east, gray] at (-0.05,{-\k*\R}) {$\t$};
  }
  \foreach \k in {1,...,4} { \node[anchor=east] at (-0.05,{-(\k-0.5)*\R}) {row $k=\k$}; }
  \node[anchor=east] at (-0.05,{-\H-0.22}) {$\Ee$};

  \foreach \k in {1,...,4} {
    \foreach \f/\a/\b/\d/\om in \faces {
      \pgfmathtruncatemacro{\on}{mod(\k,\d)==0}
      \ifnum\on=1 \fill[mrbtorange!28] ({\X+(4*(\k-1)+\f-1)*\cw},{-(\k-1)*\R}) rectangle ++(\cw,-\R); \fi
    }
    \foreach \i/\l/\d in \cells {
      \pgfmathtruncatemacro{\on}{mod(\k,\d)==0}
      \ifnum\on=1 \fill[mrbtblue!35, opacity=0.6] ({\X-1.1},{-(5*(\k-1)+\i-1)*\rh}) rectangle (\XE,{-(5*(\k-1)+\i)*\rh}); \fi
    }
  }
  \foreach \k in {1,...,4} {
    \foreach \i/\l/\d in \cells {
      \pgfmathtruncatemacro{\last}{floor(\k/\d)*\d}
      \pgfmathsetmacro{\y}{-(5*(\k-1)+\i-0.5)*\rh}
      \node[text=ci] at ({\X-0.95},\y) {$\i$};
      \node at ({\X-0.45},\y) {\ifcase\last $0$\or $\tfrac14$\or $\tfrac12$\or $\tfrac34$\or $1$\fi};
      \foreach \f/\a/\b/\d/\om in \faces {
        \pgfmathtruncatemacro{\adj}{(\i==\a) || (\i==\b)}
        \ifnum\adj=1 \ifnum\last>0
        \foreach \j in {1,...,\last} {
          \pgfmathtruncatemacro{\on}{mod(\j,\d)==0}
          \ifnum\on=1 \node[inner sep=0pt, font=\tiny] at ({\X+(4*(\j-1)+\f-0.5)*\cw},\y) {$\om$}; \fi
        }
        \fi \fi
      }
    }
  }
  \foreach \j in {1,...,4} {
    \node[text=cj] at ({\X+(4*\j-2)*\cw},0.62) {$\j$};
    \foreach \f/\a/\b/\d/\om in \faces {
      \pgfmathtruncatemacro{\on}{mod(\j,\d)==0}
      \ifnum\on=1 \node[inner sep=0pt, font=\tiny] at ({\X+(4*(\j-1)+\f-0.5)*\cw},{-\H-0.5*\rh}) {$\om$}; \fi
      \node[text=ce] at ({\X+(4*(\j-1)+\f-0.5)*\cw},0.3) {$\f$};
    }
  }
  \foreach \j in {1,2,3} { \draw[gray!60, line width=0.3pt] ({\X+4*\j*\cw},0) -- ({\X+4*\j*\cw},{-\H-\rh}); }
  \draw ({\X-0.12},0.78) -- ({\X-0.12},{-\H-\rh});
  \draw ({\X-1.1},{-\H}) -- (\XE,{-\H});
  \node[anchor=east] at ({\X-0.12},{-\H-0.5*\rh}) {$b^{(\Ee)}_{\Jj}$};
  \node at ({\X-0.95},0.3) {$\Ii$};
  \node at ({\X-0.45},0.3) {$c^{(\Ii)}_k$};
  \node[anchor=west] at (\XE,0.62) {$\Jj$};
  \node[anchor=west] at (\XE,0.3) {$\Ee$};
  \node at ({\X+8*\cw},1.35) {$A^{(\Ii,\Ee)}_{k,\Jj}$};
  \node[text=cj] at ({\X+8*\cw},0.95) {column $j$: flux $\mathbf{K}_{\textcolor{ce}{e}}^{(j)}$ computed on row $k=j$};
  \foreach \k in {1,...,4} {
    \draw[cj, dashed, line width=0.6pt] ({\X+4*(\k-1)*\cw},{-(\k-1)*\R}) rectangle ++({4*\cw},-\R);
  }
  \node[anchor=west, text=cj] at ({\X+4*\cw+0.05},{-0.5*\R}) {$k=\Jj$};

  \foreach \k in {1,2,3} {
    \draw[line width=0.6pt] (0,{-\k*\R}) -- (\XE,{-\k*\R});
    \node[anchor=west, font=\tiny] at (\XE,{-\k*\R}) {barrier};
  }

  \begin{scope}[yshift={-\H cm-0.75cm}]
    \draw[mrbtorange, line width=1.6pt] (0,-0.09) -- (0.3,-0.09);
    \fill[mrbtorange] (0.3,-0.09) circle (0.06);
    \node[anchor=west] at (0.4,-0.09) {stage flux $\mathbf{K}_{\Ee}^{(\Jj)}$ on face $\Ee$, computed on row $\Jj$};
    \draw[mrbtblue, line width=2pt] (6.35,-0.09) -- (6.65,-0.09);
    \node[anchor=west] at (6.7,-0.09) {update of cell $\Ii$ on row $k\in\mathcal{M}_{\Ii}$};
  \end{scope}
\end{tikzpicture}
\caption{Multirate Butcher tableau (\cref{def:MRBT-general}) for the 5-cell 1D mesh with $m=2$ and levels $(0,1,0,2,0)$ ($\stagesmaster=4$). The left panel shows the space--time diagram of cell updates $i\in\{1,\dots,5\}$ (blue) and stage fluxes $\mathbf{K}_e^{(j)}$ across the interior faces $e\in\{1,\dots,4\}$ (orange). The right panel displays the tableau entries $A^{(i,e)}_{k,j}$ in units of $\macrointerval$, grouped by block-rows $k$ (cells $i$) and block-columns $j$ (faces $e$), with $\mathbf{K}_e^{(j)}$ evaluated on the diagonal blocks $k=j$ (dashed), abscissae $c^{(i)}_k$ on the left, and weights $b^{(e)}_j$ at the bottom. Horizontal rules denote the row synchronization barriers (\cref{subsec:numerics-runtimes}).}
\label{fig:parallel}
\end{figure}

\Cref{fig:parallel} illustrates the assembled tableau for a 5-cell 1D mesh with $m=2$ and levels $(0,1,0,2,0)$ ($\stagesmaster=4$). The tableau is partitioned into $\stagesmaster\times\stagesmaster$ stage blocks indexed by $(k,j)$, with cell rows $i\in\{1,\dots,5\}$ within each block-row $k$ and face columns $e\in\{1,\dots,4\}$ within each block-column $j$. Each nonzero entry $A^{(i,e)}_{k,j}=\omega_e$ couples cell $i$ at row $k$ to the stage flux $\mathbf{K}_e^{(j)}$ evaluated on incident face $e$ at row $k=j$; because $A^{(i,e)}$ enters \eqref{eq:mrbt-projection-rule} via $\incidencemat_{i,e}$, each block $(k,j)$ has the sparsity pattern of $\incidencemat$.

Relative to $\stagesmaster$ single-rate steps, the multirate tableau reduces computational work by restricting both flux evaluations and state updates to their respective active sets. First, face $e$ requires $m^{\dyadiclevel{e}}$ rather than $\stagesmaster$ flux evaluations because inactive columns $j\notin\activesetlocal{e}$ vanish (for example, $\dyadiclevel{e_1}=1$ and $\activesetlocal{e_1}=\{2,4\}$ on face $e_1$, leaving blocks $j=1,3$ zero). Second, cell $i$ performs $m^{\dyadiclevel{i}}$ rather than $\stagesmaster$ updates because hold rows $k\notin\activesetlocal{i}$ retain the preceding state $\cellstateatstage{i}{k}=\cellstateatstage{i}{k-1}$. For face $e_1$, cell $2$ updates at $k\in\{2,4\}$, whereas cell $1$ updates solely at $k=4$, where both cells share the final-row weight $b^{(e_1)}$ to preserve mass conservation. In practice, the global tableau is never assembled, as \cref{sec:dyadic-layout} evaluates only the active entries row by row.

\subsection{Algebraic structure}
\label{subsec:algebraic-structure}

A MRBT defines an explicit block Runge Kutta method for \eqref{eq:graph-ode}, partitioned over the faces. For every oriented face $e$ define
\begin{align}\label{eq:face-split}
    f_e(\statevec) &:= -\massmat^{-1}\incidencemat_{:,e}\,\fluxop_e(\statevec),
    \qquad
    f_Q(\statevec) := \massmat^{-1}Q(\statevec), \\
    \text{so that}\qquad
    \statevec' &= \sum_{e\in\meshfacesor} f_e(\statevec) + f_Q(\statevec). \nonumber
\end{align}
The function $f_e$ vanishes outside the two cells of $e$ and $f_Q$ outside the cells with wells. Let $\meshfacesor(i)$ denote the faces of cell $i$; the blocks and abscissae are those of \eqref{eq:source-block}.

\begin{proposition}[Algebraic form]\label{prop:algebraic}
Fix the levels $\dyadiclevel{i}$ and the base $m$. The $\GMRK$ step of \cref{def:MRBT-general} is the explicit block Runge Kutta method
\begin{equation}\label{eq:gark-form}
    \cellstateatstage{i}{k} = \cellstate{i}^n
    + \sum_{e\in\meshfacesor(i)}\sum_{j=1}^{\stagesmaster} A^{(i,e)}_{k,j}\,\bigl(f_e(\statevec^{(j-1)})\bigr)_i
    + \sum_{j=1}^{\stagesmaster} A^{(i,Q)}_{k,j}\,\bigl(f_Q(\statevec^{(j-1)})\bigr)_i,
    \quad \statevec^{n+1} = \statevec^{(\stagesmaster)},
\end{equation}
for $k=1,\dots,\stagesmaster$, and its coefficients have the following properties.
\begin{enumerate}[label=(\roman*),leftmargin=2.2em,itemsep=2pt]
    \item \emph{Fixed coefficients.} Every entry of $A^{(i,e)}$ is $0$ or $\macrointerval\,m^{-\dyadiclevel{e}}$, and of $A^{(i,Q)}$ is $0$ or $\macrointerval\,m^{-\dyadiclevel{i}}$. They depend only on the levels, not on the state, so each stage is a fixed linear combination of evaluations of $f_e$ and $f_Q$.
    \item \emph{Explicitness.} $A^{(i,e)}_{k,j}=A^{(i,Q)}_{k,j}=0$ for $j>k$, and column $j$ multiplies the evaluation at $\statevec^{(j-1)}$. Hence stage $k$ depends only on $\statevec^{(0)},\dots,\statevec^{(k-1)}$.
    \item \emph{Cell-wise stage.} For every cell $i$, every face $e\in\meshfacesor(i)$ and every row $k$,
    \begin{equation}\label{eq:row-sums}
        \sum_{j=1}^{\stagesmaster} A^{(i,e)}_{k,j} = \sum_{j=1}^{\stagesmaster} A^{(i,Q)}_{k,j} = c^{(i)}_k\,\macrointerval .
    \end{equation}
    Hence all blocks acting on cell $i$ have the common abscissa $c^{(i)}_k$, and $t^n+c^{(i)}_k\macrointerval$ is the time of the last update of cell $i$ at or before row $k$.
    \item \emph{Common weights.} $b^{(e)}_j=A^{(i,e)}_{\stagesmaster,j}$ is the same for both cells of $e$, and $\sum_j b^{(e)}_j=\sum_j A^{(i,Q)}_{\stagesmaster,j}=\macrointerval$.
    \item \emph{Single rate limit.} If all levels coincide, every block equals $A_{k,j}=(\macrointerval/\stagesmaster)[\,j\le k\,]$ and \eqref{eq:gark-form} is $\BT(\stagesmaster)$ of \cref{lem:integer-tableau}.
\end{enumerate}
\end{proposition}

\begin{proof}
By the definition of $f_e$, $(f_e(\statevec))_i = -\incidencemat_{i,e}\fluxop_e(\statevec)/\cellmass{i} = -\incidencemat_{i,e}\mathbf{K}_e^{(j)}/\cellmass{i}$ for $\statevec=\statevec^{(j-1)}$, and $(f_Q(\statevec^{(j-1)}))_i = Q_i(\statevec^{(j-1)})/\cellmass{i}$. Substitution into \eqref{eq:gark-form} yields \eqref{eq:mrbt-projection-rule}, because $A^{(i,Q)}_{k,j}$ is nonzero exactly for $j\in\activesetlocal{i}$ with $j\le\mathrm{last}_i(k)=\max(\activesetlocal{i}\cap[0,k])$, equivalently for $j\in\activesetlocal{i}$ with $j\le k$.

(i) follows from \eqref{eq:face-weight}, \eqref{eq:mrbt-projection-rule} and \eqref{eq:source-block}. (ii) holds because $\mathrm{last}_i(k)\le k$.
(iii) The active rows of cell $i$ and face $e$ have spacings $d_i=m^{\dyadicmaxlevel-\dyadiclevel{i}}$ and $d_e=m^{\dyadicmaxlevel-\dyadiclevel{e}}$, where $d_e$ divides $d_i$ because $\dyadiclevel{e}\ge\dyadiclevel{i}$, and $\mathrm{last}_i(k)$ is a multiple of $d_i$. Hence $[1,\mathrm{last}_i(k)]$ contains $\mathrm{last}_i(k)/d_e$ active rows of $e$ of weight $\macrointerval/m^{\dyadiclevel{e}}$ and $\mathrm{last}_i(k)/d_i$ active rows of $i$ of weight $\macrointerval/m^{\dyadiclevel{i}}$, so both sums in \eqref{eq:row-sums} equal $\mathrm{last}_i(k)\,\macrointerval/m^{\dyadicmaxlevel}=c^{(i)}_k\macrointerval$.
(iv) The weights $b^{(e)}_j=\omega_e[\,j\in\activesetlocal{e}\,]$ are independent of $i$, because $\mathrm{last}_i(\stagesmaster)=\stagesmaster$ for every cell. Their sum follows from (iii) with $k=\stagesmaster$ and $c^{(i)}_{\stagesmaster}=1$.
(v) If all levels equal $L$, every row is active for every cell and face, with $\mathrm{last}_i(k)=k$ and $\omega_e=\dt_i=\macrointerval/\stagesmaster$. Writing $Y_q=\statevec^{(q-1)}$, \eqref{eq:gark-form} becomes $Y_{q+1}=\statevec^n+(\macrointerval/\stagesmaster)\sum_{j\le q}\mathcal{L}(Y_j)$, which is $\BT(\stagesmaster)$.
\end{proof}

\begin{corollary}[First order consistency]\label{cor:first-order}
Let $\fluxop$ and $Q$ be continuously differentiable and the mesh and the levels fixed. Then the $\GMRK$ step is consistent of order one: if $\statevec^n=\statevec(t^n)$ lies on a smooth solution of \eqref{eq:graph-ode}, then $\statevec^{n+1}=\statevec(t^n+\macrointerval)+\mathcal{O}(\macrointerval^2)$.
\end{corollary}

\begin{proof}
By (i), every coefficient is $\mathcal{O}(\macrointerval)$. Since $f_e$ and $f_Q$ are bounded in a neighbourhood of $\statevec^n$, every stage satisfies $\statevec^{(j)}=\statevec^n+\mathcal{O}(\macrointerval)$; by continuous differentiability, $f_e(\statevec^{(j-1)})=f_e(\statevec^n)+\mathcal{O}(\macrointerval)$, and likewise for $f_Q$. By (iv), $\statevec^{n+1}=\statevec^n+\macrointerval\bigl(\sum_e f_e(\statevec^n)+f_Q(\statevec^n)\bigr)+\mathcal{O}(\macrointerval^2)=\statevec^n+\macrointerval\,\statevec'(t^n)+\mathcal{O}(\macrointerval^2)$, which coincides with the Taylor expansion of $\statevec(t^n+\macrointerval)$ to first order.
\end{proof}

At a fixed Courant number the local error at a face between two levels is only $\mathcal{O}(\macrointerval)$, and convergence of order one is shown for two levels and linear advection in \cite[Section~5.4.1]{HundsdorferKetchesonSavostianov2015}.

\subsection{Conservation}
\label{subsec:algebraic-independence}

\begin{theorem}[Conservation]\label{thm:mrbt-mass-conservation}
For any base $m$ and any distribution of levels, the $\GMRK$ step satisfies
\begin{equation}\label{eq:mass-thm-proof}
    \one^T \massmat \statevec^{n+1} = \one^T \massmat \statevec^n + \sum_i \sum_{j\in\activesetlocal{i}} \dt_i\, Q_i\bigl(\statevec^{(j-1)}\bigr).
\end{equation}
In particular, without source and sink terms the total mass is unchanged.
\end{theorem}

\begin{proof}
On the row $\mathrm{last}_i(\stagesmaster)=\stagesmaster$ for every cell, so \eqref{eq:mrbt-projection-rule} gives $\massmat\statevec^{n+1}=\massmat\statevec^n-\incidencemat\Phi+(\text{wells})$ with $\Phi_e=\sum_j b^{(e)}_j\mathbf{K}_e^{(j)}$, a single entry per face, common to its two cells. Left multiplication by $\one^T$ and \eqref{eq:sum-zero} eliminates the flux term.
\end{proof}

Conservation is next characterized within the class of flux form methods whose final update reads
\begin{equation}\label{eq:flux-form-class} 
    \cellmass{i}\cellstate{i}^{n+1} = \cellmass{i}\cellstate{i}^n
    - \sum_{e\in\meshfacesor(i)} \incidencemat_{i,e}\sum_{j=1}^{s}\beta^{(i,e)}_j\,\fluxop_e(Y_j)
    + \sum_{j=1}^{s}\beta^{(i,Q)}_j\,Q_i(Y_j),
\end{equation}
for some $s$, stage vectors $Y_j$ and weights $\beta^{(i,e)},\beta^{(i,Q)}\in\realnumbers^{s}$. The $\GMRK$ step belongs to this class with $s=\stagesmaster$, $Y_j=\statevec^{(j-1)}$ and $\beta^{(i,e)}=b^{(e)}$, and so does the \emph{per-cell tableau}, in which each cell integrates every face at its own rate, with $\beta^{(i,e)}_j=\dt_i[\,j\in\activesetlocal{i}\,]$.

\begin{proposition}[Characterization of conservation]\label{thm:conservation-iff}
For a method of the form \eqref{eq:flux-form-class},
\begin{equation}\label{eq:mass-defect}
    \one^T\massmat\statevec^{n+1} - \one^T\massmat\statevec^{n} - \sum_i\sum_{j}\beta^{(i,Q)}_jQ_i(Y_j)
    = -\sum_{e=(i\to i')}\ \sum_{j=1}^{s}\bigl(\beta^{(i,e)}_j-\beta^{(i',e)}_j\bigr)\,\fluxop_e(Y_j).
\end{equation}
Consequently, the left hand side of \eqref{eq:mass-defect} vanishes for all values of the stage fluxes $\fluxop_e(Y_j)$ if and only if $\beta^{(i,e)}=\beta^{(i',e)}$ for every face $e=(i\to i')$.
\end{proposition}

\begin{proof}
Summing \eqref{eq:flux-form-class} over $i$, each face $e=(i\to i')$ appears twice, with $\incidencemat_{i,e}=1$ and $\incidencemat_{i',e}=-1$, which gives \eqref{eq:mass-defect}. If the weights coincide, the right hand side vanishes. Conversely, if the right hand side vanishes for all values of the stage fluxes, choosing $\fluxop_{e}(Y_{j})=1$ for one face $e$ and one stage $j$ and all other stage fluxes equal to zero gives $\beta^{(i,e)}_{j}=\beta^{(i',e)}_{j}$.
\end{proof}

For weights indexed by the regions of a partition, the identity \eqref{eq:mass-defect} is stated in \cite[Section~2]{HundsdorferKetchesonSavostianov2015} and proved for nested partitions in \cite[Proposition~3.2]{ConstantinescuSandu2007}, and the loss of conservation when the weights differ across a face is described in \cite[Section~2.1.2]{Ketcheson2013}. The present indexing by cell and face shows in addition that a separate weight vector per pair $(i,e)$ remains of flux form, a case not covered by the flux based criterion of \cite[Section~6]{HundsdorferKetchesonSavostianov2015}.

The quantification over all values of the stage fluxes makes conservation a property of the coefficients alone, independent of the flux function and the data. For a face between cells of different levels, the per-cell weights $\dt_i[\,j\in\activesetlocal{i}\,]$ and $\dt_{i'}[\,j\in\activesetlocal{i'}\,]$ have different supports; hence the per-cell tableau is not conservative for arbitrary stage fluxes (\cref{subsec:numerics-verification}). Since both weight vectors sum to $\macrointerval$, equation \eqref{eq:mass-defect} represents the difference of two quadratures of the same flux history, and it vanishes whenever that flux is constant on each substep of the coarser cell, in particular when the coarse cell is upstream.

\subsection{Relation to additive Runge Kutta methods}
\label{subsec:gark}

Generalized additive Runge Kutta (GARK) methods \cite{SanduGunther2015} integrate $y'=\sum_{q}f^{(q)}(y)$ with a splitting into terms, each with its own stages and coefficients,
\begin{equation}\label{eq:gark-general}
    Y^{(q)}_k = y^n + \macrointerval\sum_{r}\sum_{j} a^{(q,r)}_{k,j}\,f^{(r)}\bigl(Y^{(r)}_j\bigr),
    \qquad
    y^{n+1} = y^n + \macrointerval\sum_{q}\sum_{j} b^{(q)}_j\,f^{(q)}\bigl(Y^{(q)}_j\bigr).
\end{equation}
Component splittings are included by taking terms $P_if$ with $P_i=\mathbf{e}_i\mathbf{e}_i^T$ selecting component $i$.

\begin{proposition}[GARK form]\label{prop:gark}
Let $f^{(i,e)}:=P_if_e$ for every cell $i$ and face $e\in\meshfacesor(i)$, and $f^{(i,Q)}:=P_if_Q$, so that $\statevec'=\sum_{i}\bigl(\sum_{e\in\meshfacesor(i)}f^{(i,e)}+f^{(i,Q)}\bigr)$. The $\GMRK$ step is the GARK method \eqref{eq:gark-general} with $\stagesmaster$ stages for every term, stages common to all terms, $Y^{(q)}_k=\statevec^{(k-1)}$, and coefficients
\begin{equation}\label{eq:gark-coefficients}
    a^{(q,(i,e))}_{k,j} = \frac{A^{(i,e)}_{k-1,j}}{\macrointerval},
    \qquad
    a^{(q,(i,Q))}_{k,j} = \frac{A^{(i,Q)}_{k-1,j}}{\macrointerval},
    \qquad
    b^{(i,e)}_j = \frac{b^{(e)}_j}{\macrointerval},
    \qquad
    b^{(i,Q)}_j = \frac{A^{(i,Q)}_{\stagesmaster,j}}{\macrointerval},
\end{equation}
for every term $q$, where the row $k-1=0$ is zero. The weights of the two terms $f^{(i,e)}$ and $f^{(i',e)}$ that constitute a face $e=(i\to i')$ coincide.
\end{proposition}

\begin{proof}
Since $P_if_e$ vanishes outside component $i$, only the terms of that cell contribute to component $i$ of the stage equation in \eqref{eq:gark-general}, which with the coefficients \eqref{eq:gark-coefficients} is \eqref{eq:gark-form} on row $k-1$. The stage equations are explicit because $A^{(i,e)}_{k-1,j}=0$ for $j\ge k$ by \cref{prop:algebraic}~(ii). The final update is \eqref{eq:gark-form} on row $\stagesmaster$, and the weights coincide by \cref{prop:algebraic}~(iv).
\end{proof}

\Cref{prop:gark} identifies $\GMRK$ as a particular additive Runge Kutta method, the subclass of GARK in which all terms share their stages. This form is used only for the order conditions (\cref{rem:gark-second-order}) and for the comparison with the monotonicity theory of additive methods (\cref{rem:higueras}). Conservation (\cref{thm:mrbt-mass-conservation}) and the maximum principle (\cref{thm:multirate-ssp-hold}) are proved without it.

\section{Flux accumulation and ACTI}
\label{sec:dyadic-layout}
The macro step is evaluated without assembling the tableau, in one pass over its rows in which the flux of each active face is accumulated in its two cells.

\subsection{Embedding the substeps}
\label{subsec:dyadic-partition-rule}

The $q$-th substep of cell $i$ ends on MRBT row
\begin{equation}\label{eq:stage-embedding-row-def}
    k = q\,m^{\dyadicmaxlevel - \dyadiclevel{i}}, \qquad q = 1, \dots, \stageslocal{i},
\end{equation}
so the substeps of cell $i$ occupy the rows $\activesetlocal{i}$ of the MRBT, separated by hold rows. The rows of cell $i$ reduce to the local tableau $\BT(\stageslocal{i})$ of \cref{lem:integer-tableau} only when every face of $i$ has the level of $i$. In general a finer face contributes several entries of weight $\omega_e<\dt_i$ to a single substep of $i$, and these sum to $\dt_i$ by \cref{lem:tiling}. For $m=2$ the rows form a binary tree in which the macro step is halved at every level (\cref{fig:dyadic-tree}), and for general $m$ every node of the tree has $m$ children.

\subsection{The accumulation algorithm}
\label{subsec:oriented-edge-accumulation-dyadic}

\Cref{alg:flux-accumulation} uses one accumulator per cell. On every row, each active face adds its weighted flux to the accumulators of its two cells with opposite signs, and each active cell then applies its accumulator and its well term.

\begin{figure}[t]
\centering
\begin{minipage}[b]{0.42\linewidth}
\centering
\begin{tikzpicture}[>=Latex,level distance=0.72cm,
  level 1/.style={sibling distance=2.2cm},
  level 2/.style={sibling distance=1.1cm}]
\node[draw,rounded corners=2pt,minimum width=1.6cm,font=\footnotesize] {$\macrointerval$}
  child {node[draw,rounded corners=2pt,minimum width=1.2cm,font=\footnotesize] {$\macrointerval/2$}
    child {node[draw,rounded corners=2pt,minimum width=0.85cm,font=\scriptsize] {$\macrointerval/4$}}
    child {node[draw,rounded corners=2pt,minimum width=0.85cm,font=\scriptsize] {$\macrointerval/4$}}
  }
  child {node[draw,rounded corners=2pt,minimum width=1.2cm,font=\footnotesize] {$\macrointerval/2$}
    child {node[draw,rounded corners=2pt,minimum width=0.85cm,font=\scriptsize] {$\macrointerval/4$}}
    child {node[draw,rounded corners=2pt,minimum width=0.85cm,font=\scriptsize] {$\macrointerval/4$}}
  };
\end{tikzpicture}
\captionof{figure}{Nested substeps, $m=2$: a cell of level $L$ completes a substep at every node of depth $L$.}
\label{fig:dyadic-tree}
\end{minipage}\hfill
\begin{minipage}[b]{0.55\linewidth}
\centering
\footnotesize
\fbox{%
\begin{minipage}{0.93\linewidth}
\begin{enumerate}[leftmargin=1.4em,itemsep=1pt]
    \item Given the levels $\dyadiclevel{i}$, set $\dyadicmaxlevel=\max_i\dyadiclevel{i}$ and $\stagesmaster=m^{\dyadicmaxlevel}$; set $\statevec\leftarrow\statevec^n$ and $a_i\leftarrow 0$.
    \item For $k=1,\dots,\stagesmaster$, writing $\statevec^{(k-1)}$ for the state held at the start of the row, which both substeps read:
    \begin{enumerate}[leftmargin=1.2em]
        \item for face $e=(i\to i')$ with $k\in\activesetlocal{e}$: add $\omega_e\fluxop_e(\statevec^{(k-1)})$ to $a_i$ and subtract from $a_{i'}$;
        \item for cell $i$ with $k\in\activesetlocal{i}$: set $\cellstate{i}\leftarrow\cellstate{i} + (\dt_i Q_i(\statevec^{(k-1)}) - a_i)/\cellmass{i}$ and $a_i\leftarrow 0$.
    \end{enumerate}
    \item Return $\statevec^{n+1}=\statevec$.
\end{enumerate}
\end{minipage}}
\csname fst@algorithm\endcsname\expandafter\let\csname @fs@capt\expandafter\endcsname\csname @makecaption\endcsname
\captionof{algorithm}{One $\GMRK$ macro step by flux accumulation. Face fluxes are computed once per active row.}
\label{alg:flux-accumulation}
\par\box\csname @floatcapt\endcsname
\end{minipage}
\end{figure}

\subsection{Equivalence with ACTI}

$\mathsf{ACTI}$ was introduced in \cite{Jenny2020} as an asynchronous algorithm in which every cell advances in its own local time. Only its first order variant with a two-point flux is considered, whereas \cite{Jenny2020} also uses a second order flux. It is stated here in the notation of \cref{subsec:mrbt-definition}, following the pseudocode of \cite[Algorithm~1]{Hasanzade2024}. At the start of a macro step every cell computes $\dtlocalFE{i}$. The macro step is $\macrointerval=\max_i\dtlocalFE{i}$, that is \eqref{eq:dyadic-partition-rule} with $\mathrm{CFL}=1$, shortened if needed to reach the final time. Every cell receives the level \eqref{eq:dyadic-partition-rule} with $m=2$ and the substep $\dt_i=\macrointerval/2^{\dyadiclevel{i}}$, both fixed for the duration of the macro step. Each cell carries a local time $t_i$, initially $t^n$, and each face carries two running sums of integrated flux, one per cell.

The macro step is a loop over events. Let $t_{\min}=\min_i(t_i+\dt_i)$ and let $\mathcal{U}$ be the set of cells with $t_i+\dt_i=t_{\min}$, ordered by decreasing level and processed one at a time. A cell $i$ sets $t_i\leftarrow t_i+\dt_i$; for every neighbour $j$ with $t_j<t_i$ it evaluates the flux from the current values, multiplies by $\dt_i$ and adds the result to the running sum of $i$ and, with the opposite sign, to that of $j$, a neighbour with $t_j=t_i$ having already stored this flux for $i$. Cell $i$ then applies the running sums on its side of its faces and the well term $\dt_i Q_i(\cellstate{i})$ at its current value, and resets them. The loop ends when every local time equals $t^n+\macrointerval$.

\label{subsec:assembly-theorem-dyadic}

\begin{definition}\label{def:assembled-flux}
The assembled flux of a face $e$ over the macro step is the quadrature of \eqref{eq:fv-integrated-update} on the active rows of $e$, that is $\Phi_e = \sum_{j\in\activesetlocal{e}}\omega_e\,\fluxop_e(\statevec^{(j-1)})$.
\end{definition}

\begin{theorem}[Flux accumulation computes the tableau]\label{thm:dyadic-assembly}
For any base $m$ and any distribution of levels, the values produced by \cref{alg:flux-accumulation} after row $k$ are the stage values $\statevec^{(k)}$ of \cref{def:MRBT-general}, and the macro step satisfies
\begin{equation}\label{eq:macro-assembled-update}
    \massmat\statevec^{n+1} = \massmat\statevec^n - \incidencemat \Phi + \sum_i\sum_{j\in\activesetlocal{i}}\dt_i Q_i(\statevec^{(j-1)})\,\mathbf{e}_i .
\end{equation}
If in addition $\widehat f$ is a two-point flux and $Q_I$ depends on $\cellstate{I}$ alone, then for $m=2$ the algorithm is adaptive conservative time integration \cite{Jenny2020}, run with the same macro step and the same levels, the levels held fixed over the macro step and the cells of each event processed in order of decreasing level; hence $\mathsf{ACTI}$ is the explicit block Runge Kutta method of \cref{def:MRBT-general} with base two.
\end{theorem}

\begin{proof}
The proof is by induction on $k$. Before row $1$ the algorithm holds $\statevec=\statevec^n$ and $a_i=0$, which is the induction hypothesis for $k=1$ since $\mathrm{last}_i(0)=0$. Assume that the values after row $k-1$ equal $\statevec^{(k-1)}$ and that $a_i$ holds the weighted fluxes of the rows $j\in(\mathrm{last}_i(k-1),k-1]$ on which faces of $i$ were active. On row $k$ the algorithm adds the active face fluxes evaluated at $\statevec^{(k-1)}$, which are the $\mathbf{K}_e^{(k)}$ of the tableau. If $k\notin\activesetlocal{i}$ the cell remains on hold, as does $\cellstateatstage{i}{k}$. If $k\in\activesetlocal{i}$ the update adds exactly the terms of \eqref{eq:mrbt-projection-rule} with $j\in(\mathrm{last}_i(k-1),k]$ and resets $a_i$, which gives $\cellstateatstage{i}{k}$. During the active interval of a face neither of its cells changes value, so the flux is evaluated at the state at the start of that interval, as in forward Euler, and summation over the macro step gives \eqref{eq:macro-assembled-update}. For $m=2$, $\mathsf{ACTI}$ interleaves flux evaluations and cell updates across $\mathcal{U}$ and computes the same values, for three reasons. (i) The $k$-th event has $t_{\min}=t^n+k\macrointerval/\stagesmaster$ and $\mathcal{U}=\{i : k\in\activesetlocal{i}\}$, because the local times are nested multiples of $\macrointerval/2^{\dyadiclevel{i}}$ and the levels are fixed. (ii) Ordering $\mathcal{U}$ by decreasing level makes the finer cell of each face its evaluator, since $\activesetlocal{i}\subseteq\activesetlocal{e}$ puts a strictly finer neighbour ahead of $i$. Hence the multiplier $\dt_i$ of $\mathsf{ACTI}$ equals $\omega_e$ and each active face is evaluated once per row. (iii) When a face is evaluated neither of its cells has applied its update, so the flux is $\fluxop_e(\statevec^{(k-1)})$. The two-point and cell-local hypotheses are used in (iii), which makes the result independent of the ordering among equal-level cells.
\end{proof}

\subsection{Matrix form}
\label{subsec:matrix-form}

The algorithm admits a formulation in terms of matrices and vectors alone. For each row $k$ let $P^{\mathcal{E}}_k=\diag([\,k\in\activesetlocal{e}\,])_{e\in\meshfacesor}$ and $P^{\mathcal{C}}_k=\diag([\,k\in\activesetlocal{i}\,])_{i\in\meshcells}$ be the activity matrices of the faces and cells, and let $\Omega=\diag(\omega_e)$, $\Delta=\diag(\dt_i)$. These matrices are determined by the levels alone.

\begin{proposition}[Matrix form]\label{prop:matrix-form}
Let $\statevec^{(0)}=\statevec^n$ and $a^{(0)}=0\in\realnumbers^{|\meshcells|}$, and for $k=1,\dots,\stagesmaster$ let
\begin{align}
    \tilde a^{(k)} &= a^{(k-1)} + \incidencemat\,\Omega\,P^{\mathcal{E}}_k\,\fluxop\bigl(\statevec^{(k-1)}\bigr), \label{eq:matrix-acc}\\
    \statevec^{(k)} &= \statevec^{(k-1)} + P^{\mathcal{C}}_k\,\massmat^{-1}\bigl(\Delta\,Q(\statevec^{(k-1)}) - \tilde a^{(k)}\bigr), \label{eq:matrix-update}\\
    a^{(k)} &= \bigl(I-P^{\mathcal{C}}_k\bigr)\,\tilde a^{(k)} . \label{eq:matrix-reset}
\end{align}
Then $\statevec^{(k)}$ are the stage values of \cref{def:MRBT-general}, and $\statevec^{n+1}=\statevec^{(\stagesmaster)}$. A macro step therefore consists of products of the sparse, state independent matrices $\incidencemat$, $\massmat^{-1}$, $\Omega$, $\Delta$, $P^{\mathcal{E}}_k$ and $P^{\mathcal{C}}_k$ with vectors, together with evaluations of $\fluxop$ and $Q$. Since $P^{\mathcal{E}}_k$ and $P^{\mathcal{C}}_k$ discard the inactive entries, an implementation evaluates $\fluxop$ and $Q$ only on the faces and cells active at row $k$.
\end{proposition}

\begin{proof}
Relations \eqref{eq:matrix-acc}--\eqref{eq:matrix-reset} restate the two steps of \cref{alg:flux-accumulation} on row $k$, with $P^{\mathcal{E}}_k$ selecting the active faces, $\incidencemat\Omega$ adding their weighted fluxes to the accumulators of both adjacent cells with opposite signs, $P^{\mathcal{C}}_k$ selecting the active cells and $I-P^{\mathcal{C}}_k$ resetting their accumulators. The claim follows from \cref{thm:dyadic-assembly}.
\end{proof}

For affine flux and source, as for a passive tracer, the macro step is a single affine map (\cref{cor:affine-map}).

\section{Runge Kutta structure and the maximum principle}
\label{sec:rk-ssp}
The macro step of \cref{sec:dyadic-layout} is an explicit Runge Kutta method on the graph. This section determines when it satisfies a discrete maximum principle.

\subsection{Runge Kutta methods on the graph}
\label{subsec:rk-stage-edge-fields}

Consider an explicit Runge Kutta method $(\mathbf{A},b,c)$ for \eqref{eq:graph-ode} without wells, with stages $Y_r$ and stage fluxes $\fluxop(Y_j)$. Its stages are $Y_r=\statevec^n-\massmat^{-1}\incidencemat(\macrointerval\sum_{j<r}a_{rj}\fluxop(Y_j))$, and it updates the cells through the single assembled flux $\Phi_{\mathrm{RK}}=\macrointerval\sum_r b_r\fluxop(Y_r)$. Hence it conserves $\one^T\massmat\statevec$ by \eqref{eq:sum-zero}. The step of $\GMRK$ replaces the single $b$ by one $b^{(e)}$ per face, and it conserves mass because the two cells of a face share this vector (\cref{thm:mrbt-mass-conservation}).

\subsection{Shu Osher form}
\label{subsec:ssp-dmp}

For single rate methods, invariance of convex sets is classically established through the Shu Osher form \cite{GottliebShuTadmor2001}.

\begin{proposition}\label{prop:ssp-dmp}
Assume that the forward Euler step maps a convex set $\convexset$ into itself for $\tau\le\tau^{\FE}$, and let $\statevec^n\in\convexset$. Let the $s$ stage method be written as $V^{(0)}=\statevec^n$ and $V^{(i)} = \sum_{0\le j<i} \bigl(\sigma_{ij}V^{(j)} + \macrointerval\,\gamma_{ij}\mathcal{L}(V^{(j)})\bigr)$ for $i=1,\dots,s$, with $\statevec^{n+1}=V^{(s)}$, $\sigma_{ij},\gamma_{ij}\ge 0$, $\sum_{j}\sigma_{ij}=1$ and the standard convention $\sigma_{ij}=0 \implies \gamma_{ij}=0$. If $\macrointerval\le C\,\tau^{\FE}$ with $C=\min_{\gamma_{ij}>0}\sigma_{ij}/\gamma_{ij}$, then every stage lies in $\convexset$.
\end{proposition}

\Cref{prop:ssp-dmp} does not apply to the multirate method, since cells of different levels are never advanced with a common step.

\begin{remark}[Second-order GARK coupling conditions and base $m\ge 2$]\label{rem:gark-second-order}
The class considered is that of \cref{def:MRBT-general} with arbitrary weights shared by the two cells of each face, in which every cell holds its state between its active rows; the second order method of \cite{ConstantinescuSandu2007} is not of this form. For second order the GARK conditions are $\sum_k b^{(q)}_k=1$ for each term $q$ together with $\sum_{k,j} b^{(q)}_k a^{(q,r)}_{k,j}=\tfrac12$ for every pair $(q,r)$ \cite{SanduGunther2015,GuntherSandu2016}, the diagonal case $q=r$ being the classical $\sum_k b^{(q)}_k c^{(q)}_{k-1}=\tfrac12$. Since the stage blocks \eqref{eq:gark-coefficients} do not depend on $q$, the inner sum is the abscissa $c^{(r)}_{k-1}$ of term $r$. In a mesh with levels $0$ and $1$ only, let a cell $I$ of level $0$ share a face $e$ with a cell $J$ of level $1$, so that $\stagesmaster=m$ and $b^{(I,e)}_k=1/m$ for $k=1,\dots,m$. The coupling with $J$, whose abscissae are $(k-1)/m$, gives $\frac{m-1}{2m}\ne\frac12$, and the coupling with $I$, which performs no update inside the macro step, gives $0$ for every choice of weights. Repeated single rate forward Euler with $s$ substeps gives $\frac{s-1}{2s}$. A single rate cascade with other weights can satisfy the condition, as does the explicit midpoint method $b=(0,1)$ at $s=2$, but its SSP coefficient is zero, so \cref{prop:ssp-dmp} gives no bound-preserving step. Embedding and bound preservation are separate requirements. Embedding in the MRBT rows requires the abscissae of the internal method to be multiples of $1/m$, which holds for Heun's method at every base and for the explicit midpoint method, classical RK4 and SSPRK3 at $m=2$. The abscissae $(0,1,\tfrac12)$ of SSPRK3 lie on the row grid, so the base need not equal the number of stages. Bound preservation through \cref{prop:ssp-dmp} requires a positive SSP coefficient, which among these four methods holds for Heun's method and SSPRK3 alone.
\end{remark}

\subsection{The maximum principle}
\label{subsec:multirate-dmp}

\begin{lemma}\label{lem:tiling}
Let $e$ be a face of cell $i$ and let $k\in\activesetlocal{i}$ with previous active row $k'=\mathrm{last}_i(k-1)\in\activesetlocal{i}\cup\{0\}$. Then $\sum_{j\in\activesetlocal{e},\ k'<j\le k}\omega_e = \dt_i$.
\end{lemma}

\begin{proof}
The interval $(k',k]$ contains $m^{\dyadicmaxlevel-\dyadiclevel{i}}$ rows, of which every $m^{\dyadicmaxlevel-\dyadiclevel{e}}$-th belongs to $\activesetlocal{e}$. Hence it contains $m^{\dyadiclevel{e}-\dyadiclevel{i}}$ active rows of the face, each of weight $\macrointerval/m^{\dyadiclevel{e}}$, and their weights sum to $\macrointerval/m^{\dyadiclevel{i}}=\dt_i$.
\end{proof}

\begin{theorem}[Discrete maximum principle]\label{thm:multirate-ssp-hold}
Let the flux be a monotone two-point flux, consistent with the wells as in \eqref{eq:rhs-decomp}, with $Q_i$ depending on $\cellstate{i}$ alone. With the state bounds $\underline u,\overline u$ of \cref{subsec:local-monotonicity} (reducing to the data extrema without wells, where consistency of $\widehat f$ and $\sum_{J\in\meshneighborhood{i}}|\Gamma_{iJ}|n_{i\to J}=0$ give $(\incidencemat\fluxop(c\one))_i=0$ for every constant $c$), let every $i\in\meshcellsph$ satisfy $\dt_i\le\dtlocalFE{i}$ with $\lambda_{iJ}\ge\sup_{[\underline u,\overline u]^2}|\partial\widehat f/\partial u_R|$ in \eqref{eq:local-fe-limit}. Then for any base $m$ every stage value of a physical cell lies in $[\underline u,\overline u]$; in particular $\underline u\le\cellstate{i}^{n+1}\le\overline u$ for every $i\in\meshcellsph$.
\end{theorem}

\begin{proof}
The proof is by induction on the rows $k=0,\dots,\stagesmaster$, and the case $k=0$ holds by definition. Assume $\cellstateatstage{K}{l}\in[\underline u,\overline u]$ for all $K\in\meshcellsph$ and all $l<k$. On row $k$, if $k\notin\activesetlocal{i}$ the cell is on hold and $\cellstateatstage{i}{k}=\cellstateatstage{i}{k-1}$. If $k\in\activesetlocal{i}$, let $k'=\mathrm{last}_i(k-1)\in\activesetlocal{i}\cup\{0\}$. Between $k'$ and $k$ cell $i$ keeps the value $v=\cellstateatstage{i}{k'}$, so each flux it receives is evaluated at $v$ and at the neighbour state $\cellstateatstage{J}{j-1}$ across face $e$ on row $j$. The update is derived face by face, because \eqref{eq:rhs-decomp} holds at a single state whereas these neighbour states belong to different rows. By conservativity the contribution of face $e=(i,J)$ on an active row $j$ of $e$ is $-\omega_e|\Gamma_{iJ}|\widehat f(v,\cellstateatstage{J}{j-1};n_{i\to J})/\cellmass{i}$, and the proof of \cref{prop:flux-decomposition}, applied to this face alone, splits it into a constant-state part $-\omega_e|\Gamma_{iJ}|\widehat f(v,v;n_{i\to J})/\cellmass{i}$ and an increment $\omega_e\,\alpha^{(j)}_{iJ}(\cellstateatstage{J}{j-1}-v)$, with $\alpha^{(j)}_{iJ}$ from \eqref{eq:flux-decomp-coeffs} at $(v,\cellstateatstage{J}{j-1})$. By \cref{lem:tiling} the active rows of $e$ in $(k',k]$ have total weight $\dt_i$ for every level of $e$, so the constant-state parts sum to $-\dt_i(\incidencemat\fluxop(v\one))_i/\cellmass{i}$, one term per face at the single state $v$. After the addition of $\dt_i Q_i$ at $v$, the well consistency of \eqref{eq:rhs-decomp} cancels the production and leaves one injection term, so that
\[
    \cellstateatstage{i}{k} = v + \sum_{e=(i,J)}\ \sum_{\substack{j\in\activesetlocal{e}\\ k'<j\le k}} \omega_e\,\alpha^{(j)}_{iJ}\bigl(\cellstateatstage{J}{j-1}-v\bigr) + \dt_i\,\alpha^{(k)}_{\mathrm{inj},i}\bigl(c_{\mathrm{inj}}-v\bigr),
\]
with $0\le\alpha^{(j)}_{iJ}\le\lambda_{iJ}|\Gamma_{iJ}|/\cellmass{i}$ because $(v,\cellstateatstage{J}{j-1})\in[\underline u,\overline u]^2$ by the induction hypothesis, and $0\le\alpha^{(k)}_{\mathrm{inj},i}\le L_{f_w}q_{\mathrm{inj},i}/\cellmass{i}$. A second application of \cref{lem:tiling}, to the increments, shows that the coefficients of the differences sum to at most $\dt_i/\dtlocalFE{i}\le 1$, as in \cref{lem:convex-combo}. A face joining cell $i$ to the sink has $\alpha=0$, since the outflow flux does not depend on the value of the sink, so only physical neighbours occur and the induction hypothesis on $\meshcellsph$ suffices. Hence $\cellstateatstage{i}{k}$ is a convex combination of $v$, of physical neighbour values at earlier rows $j-1<k$, and of $c_{\mathrm{inj}}$, all of which lie in $[\underline u,\overline u]$ by the induction hypothesis and the definition of $\underline u,\overline u$.
\end{proof}

The hypothesis of the theorem involves each cell separately. The only global quantity is the interval $[\underline u,\overline u]$ on which $\lambda_{iJ}$ bounds $|\partial\widehat f/\partial u_R|$, as in \cref{lem:convex-combo}. The restriction is therefore local to each cell, as in \cite[Theorem~1]{Bremer2022}, but the proof uses the nesting $\activesetlocal{i}\subseteq\activesetlocal{e}$ through \cref{lem:tiling}, which is not needed in that one dimensional result.

\begin{remark}[Monotonicity theory for additive methods]\label{rem:higueras}
Through \cref{prop:gark}, the monotonicity theory for additive Runge Kutta methods \cite{Higueras2006}, which requires absolute monotonicity of all the coefficient matrices jointly, applies to $\GMRK$. For a cell of level $0$ whose forward Euler limit $\macrointerval$ is shared equally by a face to a slow neighbor and a face to a cell of level $L$, \cref{thm:multirate-ssp-hold} admits the macro step $\macrointerval$. Per-term monotonicity in the maximum norm, however, fails for flux form splittings \cite[Section~6]{HundsdorferKetchesonSavostianov2015}, so that theory yields no bound-preserving step for the splitting of \cref{prop:gark}. \Cref{thm:multirate-ssp-hold} is therefore a substitute for that theory and not a sharpening of it, and it is available because each term changes a single cell.
\end{remark}

\begin{corollary}[Linear transport]\label{cor:affine-map}
Let $\fluxop(\statevec)=\mathbf{F}\statevec$ with a fixed sparse matrix $\mathbf{F}$ and $Q(\statevec)=q_{\mathrm{inj}}c_{\mathrm{inj}} - D_{\mathrm{prod}}\statevec$ with $D_{\mathrm{prod}}=\diag(q_{\mathrm{prod},i})$, as for the upwind transport of a passive tracer by a fixed velocity field. Then the restriction $\statevec_{\mathrm{ph}}$ of $\statevec$ to $\meshcellsph$ satisfies
\begin{equation}\label{eq:affine-map}
    \statevec_{\mathrm{ph}}^{n+1} = \mathcal{A}\,\statevec_{\mathrm{ph}}^n + c_{\mathrm{inj}}\,g ,
\end{equation}
with a matrix $\mathcal{A}\in\realnumbers^{|\meshcellsph|\times|\meshcellsph|}$ and a vector $g\in\realnumbers^{|\meshcellsph|}$ independent of the state. If the velocity field is consistent with the wells as in \eqref{eq:rhs-decomp}, then $\mathcal{A}\one + g = \one$ for every step size. If moreover the flux is monotone and $\dt_i\le\dtlocalFE{i}$ for every $i\in\meshcellsph$, then $\mathcal{A}\ge 0$ and $g\ge 0$ entrywise, so each row is a convex combination.
\end{corollary}

\begin{proof}
Since $\fluxop$ and $Q$ are affine, each row of \eqref{eq:matrix-acc}--\eqref{eq:matrix-reset} is an affine map of $(\statevec^{(k-1)},a^{(k-1)})$. The composition of the $\stagesmaster$ rows from $(\statevec^n,0)$, restricted to $\meshcellsph$, gives \eqref{eq:affine-map}, because $\cellstate{\mathrm{sink}}$ does not enter the update of a physical cell. Under well consistency the display in the proof of \cref{thm:multirate-ssp-hold} holds for every step size, and its right hand side is a combination of earlier stage values and $c_{\mathrm{inj}}$ whose coefficients sum to one. This property is preserved by composition, hence $\mathcal{A}\one+g=\one$. If in addition $\dt_i\le\dtlocalFE{i}$, the coefficients are nonnegative, and so are the entries of $\mathcal{A}$ and $g$.
\end{proof}

For a nonlinear two-point flux the same argument gives $\statevec_{\mathrm{ph}}^{n+1}=\mathcal{A}(\statevec^n)\statevec_{\mathrm{ph}}^n+c_{\mathrm{inj}}g(\statevec^n)$ with the same two properties.

\section{Numerical results}
\label{sec:numerics}

The algebraic form is first verified against the implementation. The method is then applied to four transport problems, namely Buckley--Leverett transport in one dimension, the two dimensional Burgers equation, for which \cite{Ern2022} provides a comparison at comparable accuracy, and tracer and two-phase transport in the full SPE10 model and in a fractured medium.

\subsection{Implementations and run times}
\label{subsec:numerics-runtimes}

All problems are run on an Apple M3 Pro (12 CPU cores, 18-core GPU, unified memory) with a CPU and a GPU implementation of the same algorithm. Both evaluate the tableau row by row as in \cref{alg:flux-accumulation} (\cref{fig:parallel}): rows in sequence, since $A^{(i,e)}_{k,j}=0$ for $j>k$, and the cells of a row in parallel, in the two phases of \eqref{eq:matrix-acc}--\eqref{eq:matrix-reset}, each ending with a barrier. In the first phase, each cell adjacent to an active face sums the signed fluxes $\mathbf{K}_e^{(k)}$ of its active faces into its own accumulator; with one writer per accumulator, no atomics are needed, at the cost of evaluating each flux twice. In the second, the cells with $k\in\activesetlocal{i}$ apply and reset their accumulators. Sorting the second-phase cells by decreasing level, and the first-phase cells by decreasing maximum face level, makes each phase's cells on every row a prefix of a fixed list whose length is set by the lowest active level, generalizing the level-sorted update lists of $\mathsf{ACTI}$ for $m=2$ \cite[Section~2.5]{Hasanzade2024}. A row thus costs two barriers plus work proportional to its active faces and cells (\cref{subsec:numerics-spe10}). The CPU code runs in double precision and reports the faster of 6 and 12 threads; the GPU code runs each macro step as one single-precision Metal kernel with 1024 threads per core. For $m=2$, \cref{tab:runtimes} lists the wall-clock time of a complete run (including index sets and kernel compilation, but not set-up shared by both codes) and the mean time per macro step.

\begin{table}[!htbp]
\centering
\footnotesize
\caption{Wall-clock time, $m=2$: complete run and time per macro step of the CPU and GPU codes, and their ratio. Buckley--Leverett is \cref{subsec:numerics-buckley-leverett} on $10^4$ cells; Burgers uses the mesh with $N=1421$ of \cref{tab:eg-burgers}.}
\label{tab:runtimes}
\renewcommand{\arraystretch}{1.1}
\setlength{\tabcolsep}{2.5pt}
\begin{tabular}{lrrrrrrrr}
\toprule
 & & & & \multicolumn{2}{c}{complete run} & \multicolumn{2}{c}{per macro step} & \\
\cmidrule(lr){5-6}\cmidrule(lr){7-8}
problem & cells & steps & $\stagesmaster$ & CPU [s] & GPU [s] & CPU [ms] & GPU [ms] & ratio \\
\midrule
Buckley--Leverett & $10{,}000$ & $17{,}185$ & $64$ & $21.7$ & $11.3$ & $1.25$ & $0.64$ & $1.9$ \\
Burgers & $2{,}019{,}241$ & $353$ & $8$ & $47.9$ & $6.8$ & $135$ & $18.6$ & $7.0$ \\
SPE10, tracer & $1{,}094{,}421$ & $68$ & $4096$ & $13.9$ & $3.7$ & $184$ & $39.7$ & $3.8$ \\
SPE10, 2-phase & $1{,}094{,}421$ & $68$ & $8192$ & $29.3$ & $6.2$ & $408$ & $79.7$ & $4.7$ \\
fractured, tracer & $1{,}000{,}000$ & $50$ & $16{,}384$ & $92.6$ & $22.5$ & $1847$ & $437$ & $4.1$ \\
fractured, 2-phase & $1{,}000{,}000$ & $50$ & $32{,}768$ & $213.6$ & $44.0$ & $4269$ & $876$ & $4.9$ \\
\bottomrule
\end{tabular}
\end{table}

The GPU code is faster by a factor of $1.9$ to $7.0$, and the two codes agree to $1.2\times10^{-3}$ at the end of the runs. Neither uses the hardware fully: both synchronize all threads twice per MRBT row, and the mean number of updated cells per row, $\sum_I\stageslocal{I}/\stagesmaster$, is about $2\times10^6$ for Burgers, which therefore has the largest ratio, but only $500$ to $600$ for SPE10 and about $3{,}000$ for the fractured medium, fewer than the $18{,}432$ threads of the GPU. Synchronizing only neighbouring levels, distributing the levels over the cores, and equal precision in both codes are left for future work.

\subsection{Measures of error and work}

\label{subsec:numerical-protocol}

Let $\statevec_{\mathrm{SR}}^n$ denote the single rate solution, advanced with the finest substep in every cell. Conservation is quantified by the relative mass residual
\begin{equation}\label{eq:numerical-mass-defect}
    \mathcal{R}_{\mathrm{mass}}(t^n) := \frac{\bigl|\one^T\massmat\statevec^n_{\GMRK}-\one^T\massmat\statevec^0_{\GMRK}-(\text{injected}-\text{produced})\bigr|}{\max\bigl(1,\ \one^T\massmat\statevec^0_{\GMRK},\ \text{injected}\bigr)},
\end{equation}
and the maximum principle by the bound violation, the largest amount by which a physical cell leaves the range of the initial and injected states (\cref{thm:multirate-ssp-hold}). The sums run over $\meshcellsph$. By \cref{thm:mrbt-mass-conservation} on the extended node set, $\one^T\massmat\statevec^n-\one^T\massmat\statevec^0=\text{injected}-\text{produced}$ with $\text{produced}$ the well production plus $m_{\mathrm{sink}}u^n_{\mathrm{sink}}$, so $\mathcal{R}_{\mathrm{mass}}$ vanishes in exact arithmetic. The reduction in work is measured separately for cell updates and face fluxes,
\begin{equation}\label{eq:numerical-work-ratios}
    \mathcal{S}_{\mathrm{cell}} := \frac{|\meshcellsph|\,\stagesmaster}{\sum_{I\in\meshcellsph}\stageslocal{I}},
    \qquad
    \mathcal{S}_{\mathrm{flux}} := \frac{|\meshfaces|\,\stagesmaster}{\sum_{\{I,J\}\in\meshfaces}\max(\stageslocal{I},\stageslocal{J})}.
\end{equation}
These ratios count operations and are not measurements of run time.

The mass residual and the bound violation are structural: by \cref{thm:mrbt-mass-conservation,thm:multirate-ssp-hold} they vanish independently of the accuracy, so they verify the implementation and the hypotheses, not the error. The error in time is measured against a reference where one exists (\cref{subsec:numerics-buckley-leverett,subsec:numerics-burgers}); on the two large problems the bases are compared with each other, which tests the cells whose number of substeps varies with $m$, but not those of level $0$, which are the same for every base by \eqref{eq:dyadic-partition-rule}.

In \cref{subsec:numerics-buckley-leverett,subsec:numerics-fractured} the injected fluid enters through a source term in the inflow boundary cells, applied on their substeps, and leaves through the outflow boundary faces joining the boundary cells to the sink node of \cref{subsec:mesh-graph}, which carry the upwind flux \eqref{eq:wetting-flux}. All results below, including the figures, are obtained with the CPU code; the GPU code is used only for the run times.

\subsection{Verification of the algebraic form}
\label{subsec:numerics-verification}

On a small heterogeneous grid with the well pattern of \cref{subsec:numerics-spe10}, one macro step of the implementation agrees with a direct row-by-row evaluation of \eqref{eq:mrbt-projection-rule} to $2.3\times10^{-14}$ for $m=2,3,4$, and with the matrix form of \cref{prop:matrix-form} and the affine map of \cref{cor:affine-map} to rounding error. The row sums, the weights and the identity $\mathcal{A}\one+g=\one$ are reproduced in the artefact \cite{docker}. The per-cell tableau of \cref{subsec:algebraic-independence} differs by $15$ to $19\%$ of the solution and does not conserve mass, in accordance with \cref{thm:conservation-iff}.

\subsection{Buckley--Leverett transport}
\label{subsec:numerics-buckley-leverett}

This test uses the fractional flow of \cref{subsec:physics} with quadratic relative permeabilities, $\mu_o/\mu_w=2$ and fixed total flux $q=1$ on $(0,1)$, discretized with 200 uniform cells and the upwind flux \eqref{eq:wetting-flux}. Water is injected at $x=0$ into a domain with $S=0$ until one pore volume has been injected. The porosity varies smoothly,
\begin{equation*}
    \log_{10}\cellporosity{}(x) = \log_{10}0.2 - 1.6\,e^{-((x-0.3)/0.1)^2},
\end{equation*}
so the local forward Euler limits, which are proportional to $\cellporosity{I}$, decrease by up to a factor of 40 towards $x=0.3$. With $\mathrm{CFL}=0.9$, $\macrointerval$ is $\mathrm{CFL}$ times the largest local forward Euler limit, reduced so that $T$ is reached in an integer number (344) of macro steps. For $m=2$, the cells occupy all levels from 0 to 6, so $\stagesmaster=64$; the levels are set by the porosity and do not follow the front.

\begin{figure}[H]
\centering
\begin{tabular}{cc}
\safeincludegraphics[width=0.34\linewidth]{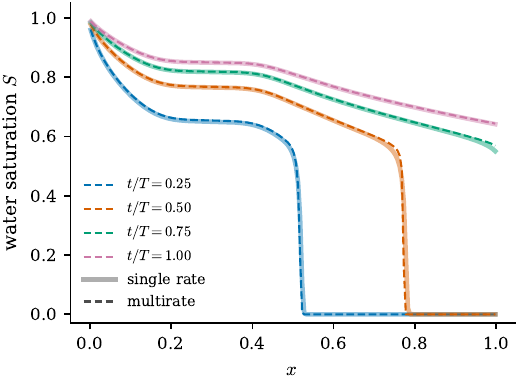} &
\safeincludegraphics[width=0.34\linewidth]{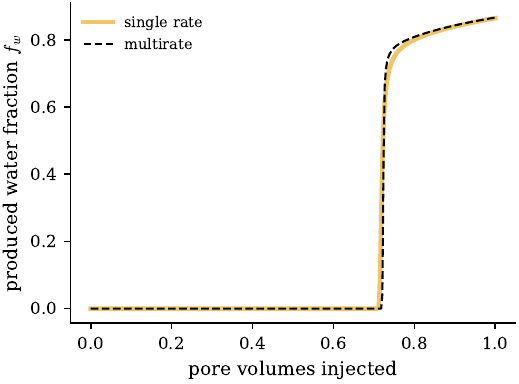} \\
\safeincludegraphics[width=0.34\linewidth]{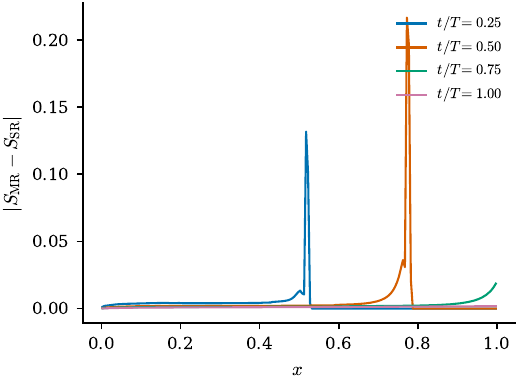} &
\safeincludegraphics[width=0.34\linewidth]{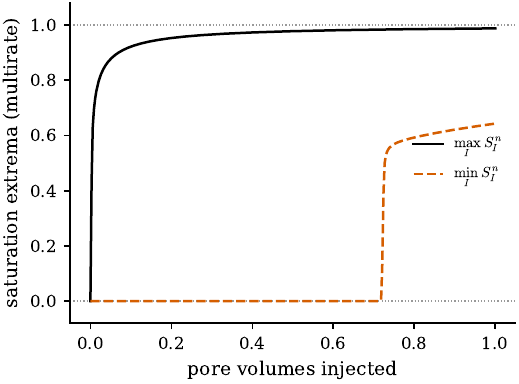}
\end{tabular}
\caption{Buckley--Leverett transport, $m=2$. Top left: multirate (dashed) and single-rate (solid) saturations at $t/T=\tfrac14,\tfrac12,\tfrac34,1$. Top right: water fraction $f_w(S)$ of the produced stream. Bottom left: $|S_{\mathrm{MR}}-S_{\mathrm{SR}}|$ at the same times. Bottom right: maximum and minimum of the multirate saturation.}
\label{fig:bl-results}
\end{figure}

\Cref{fig:bl-results} compares the solution for $m=2$ with the single-rate solution. They differ only at the front, by at most 0.13 at $t/T=\tfrac14$ and 0.22 at $t/T=\tfrac12$, a displacement of about one cell; more than ten cells behind it, the difference stays below $1.2\times10^{-2}$. The storage-weighted relative $L^1$ difference at the final time, $E_1(T)=\sum_I\cellmass{I}|\cellstate{\GMRK,I}-\cellstate{\mathrm{SR},I}|/\sum_I\cellmass{I}|\cellstate{\mathrm{SR},I}|$, the usual measure for discontinuous solutions \cite{LeVeque2002,Giuliani2022}, is $1.5\times10^{-3}$. The produced water fraction exceeds 0.01 after 0.721 pore volumes, against 0.715 for the single-rate solution. The mass residual stays below $3.1\times10^{-16}$ and the saturation in $[0,1]$ throughout, as stated by \cref{thm:multirate-ssp-hold}, and the work ratios \eqref{eq:numerical-work-ratios} are $\mathcal{S}_{\mathrm{cell}}=8.6$ and $\mathcal{S}_{\mathrm{flux}}=8.2$.

\begin{figure}[!htbp]
\centering
\safeincludegraphics[width=\linewidth]{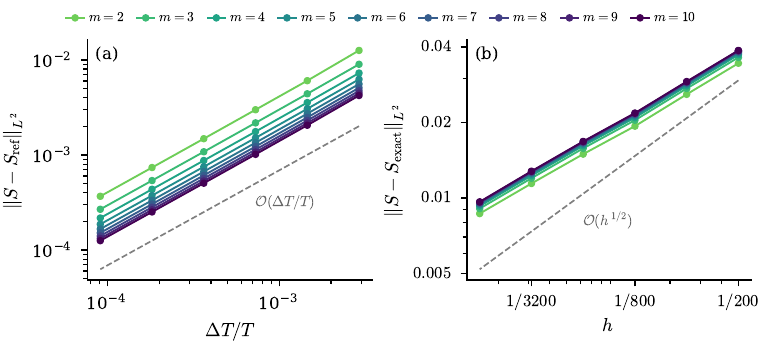}
\caption{Buckley--Leverett transport, errors at $t/T=\tfrac14$ for $m=2,\dots,10$. (a) In time on the mesh of $200$ cells: $\|S-S_{\mathrm{ref}}\|_{L^2}$ against the macro step at fixed levels, dashed $\mathcal{O}(\macrointerval/T)$. (b) To the exact solution: $\|S-S_{\mathrm{exact}}\|_{L^2}$ against $h$, mesh and macro step refined together, dashed $\mathcal{O}(h^{1/2})$.}
\label{fig:bl-convergence}
\end{figure}

In the pore volume coordinate $\tau(x)=\int_0^x\cellporosity{}(\xi)\dd\xi$ the problem becomes $\partial_tS+\partial_\tau f_w(S)=0$ with $S=1$ at $\tau=0$ and $S=0$ at $t=0$, solved by the Buckley--Leverett wave, with $S=0$ ahead of the front $\tau=f_w'(S_f)\,t$ and $S=(f_w')^{-1}(\tau/t)$ behind it, where $f_w'(S_f)=f_w(S_f)/S_f$ and here $S_f=1/\sqrt3$. Let $S_{h,\macrointerval}$ denote the multirate solution at cell size $h$ and macro step $\macrointerval$, and $S_h$ its limit as $\macrointerval\to0$. The error splits into the error in time $S_{h,\macrointerval}-S_h$, the only part depending on $\macrointerval$, and the error in space; both are measured in $\|v\|_{L^2}=(\sum_I|\Omega_I|v_I^2)^{1/2}$ at $t/T=\tfrac14$ for $m=2,\dots,10$ (\cref{fig:bl-convergence}).

For the error in time, the mesh of $200$ cells and the levels of $\macrointerval_0=T/344$ are kept and $\macrointerval=\macrointerval_0/2^k$, $k=0,\dots,5$, so every substep is halved at each refinement and stays below the local forward Euler limit of its cell; $S_h$ is approximated by the single-rate forward Euler solution $S_{\mathrm{ref}}$ with step $\macrointerval_0/2^{16}$. The error decreases with order $1.00$ to $1.06$ for every base (\cref{fig:bl-convergence}(a)), as stated by \cref{cor:first-order}. For the total error, mesh and macro step are refined together, $N=200\cdot2^j$ and $\macrointerval=T/(344N/200)$, so that $\macrointerval/h$, the levels and $\stagesmaster$ are the same on every mesh. It decreases at the rate $0.37$ to $0.42$ (\cref{fig:bl-convergence}(b)), and $0.81$ to $0.90$ in $L^1$; for an error of order one in a band of a few cells around the shock, order one in $L^1$ is order one half in $L^2$. The saturation remains in $[0,1]$ in all runs.

Both experiments are needed: the error in space, $4.1\times10^{-2}$ on $200$ cells, is three to ten times the error in time at $\macrointerval_0$, so the error to the exact solution does not reveal the order in time, also under mesh refinement, since every substep is bounded by $\dtlocalFE{I}\propto h$. The two errors moreover have opposite signs: the numerical diffusion of the upwind flux for linear advection is $\tfrac12|a|h(1-\nu)$ at Courant number $\nu$, of which $-\tfrac12|a|h\nu$ is due to the forward Euler step.

The vertical shift between bases in \cref{fig:bl-convergence}(a) comes from the level selection \eqref{eq:dyadic-partition-rule}: rounding each substep down to $\macrointerval/m^{\dyadiclevel{I}}\in(\dtlocalFE{I}/m,\dtlocalFE{I}]$ lowers the mean local Courant number as $m$ grows, reducing the error in time at the cost of about $\frac{m-1}{\ln m}$ times more cell updates. In the total error all bases are nearly equally accurate, $m=2$ slightly more so because its larger $\nu$ cancels more of the upwind diffusion. Hence $m=2$ minimizes the work, while error and stability are uniform across the bases (\cref{rem:gark-second-order}).

\subsection{The Burgers equation}
\label{subsec:numerics-burgers}

The next problem, from \cite{Ern2022}, is solved there with continuous $\mathbb{P}_1$ elements and explicit invariant-domain-preserving Runge--Kutta methods at $\mathrm{CFL}=0.25$, whose stages combine the forward Euler step of the low-order graph viscosity method \cite{GuermondPopov2016}, itself of the graph form \eqref{eq:graph-ode} (\cref{rem:scope-graph}), with a convex-limited high-order update, on one global step. That approach raises the temporal order of all unknowns at once, whereas $\GMRK$ keeps the forward Euler step and varies its size between cells, so the two are complementary. The comparison is with their RK(2,1;1). Here, the cell-centred scheme of \cref{sec:main-ideas} is used with $m\in\{2,3,4\}$ on tensor-product quadrilateral meshes, $\mathrm{CFL}=0.9$, and $\macrointerval$ chosen as in \cref{subsec:numerics-buckley-leverett} but capped at 64 times the smallest local forward Euler limit. Errors are area-weighted relative $L^1$ errors against the exact cell averages. In each direction the meshes are uniform on an interval containing the region where the exact solution is nonconstant for $t\in[0,T]$; outside it the cells, of lower levels, are seven times larger, with a smooth transition.

The problem, the value of $a$ and the exact solution are taken from \cite[Section~6.1]{GuermondPopov2017}, the source of the test in \cite{Ern2022}: the inviscid Burgers equation $\partial_t u + \nabla\cdot(\tfrac12 u^2\,\mathbf{1})=0$ on $(-0.25,1.75)^2$ with periodic boundary conditions (immaterial, since the solution is constant near the boundary for $t\le T$), $T=0.65$, and initial datum $1$ on $[0.5,1.5]^2$ and $-a=-0.75$ elsewhere.\footnote{Both references print the support as $|x_1-1/2|\le1$, $|x_2-1/2|\le1$, a typographical error for $|x_1-1|\le1/2$, $|x_2-1|\le1/2$: the anchoring $z_1=x_1-1/2$ of the published exact solution and Fig.~4.3 of \cite{Ern2022} both give $[0.5,1.5]^2$.} With the Godunov flux and no sources or sinks, the bounds of \cref{thm:multirate-ssp-hold} reduce to $[-a,1]$, and the local forward Euler limits depend only on the cell sizes and on the bound $\max(1,a)$ of $|u|$ on this invariant domain, so the levels are fixed for the whole run. Since the flux depends only on $x+y$, the exact solution follows from one-dimensional Riemann solutions along $x-y=\mathrm{const}$, and the uniform zone is $[0.5-aT-0.02,\ 1.5+(1-a)T/2+0.02]$ in each direction.

\begin{figure}[!htbp]
\centering
\safeincludegraphics[width=0.8\linewidth]{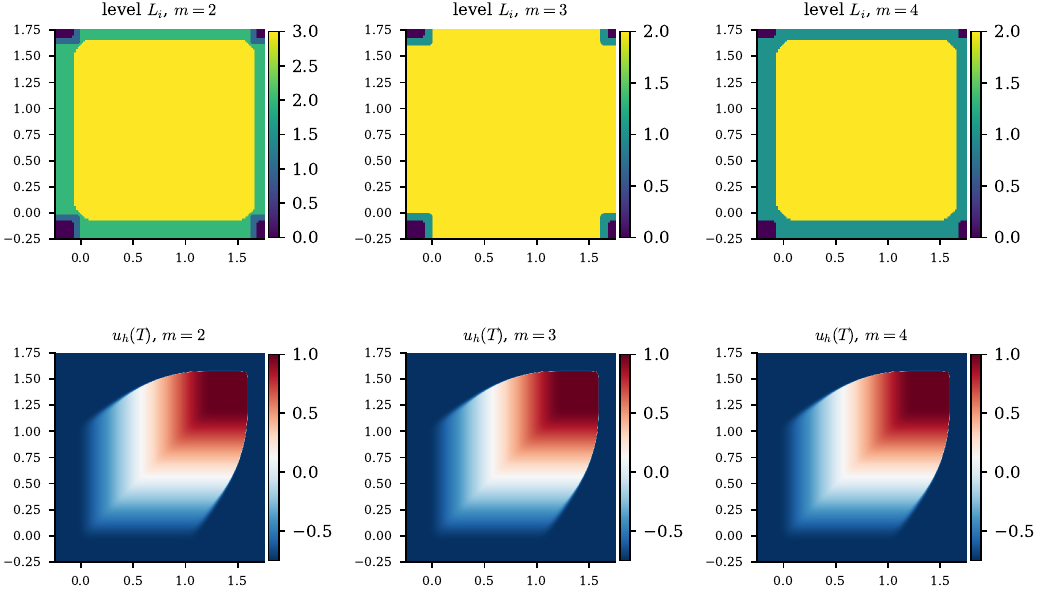}
\caption{Burgers equation on the mesh with $N=587$. Top: levels $L_i$ for $m=2,3,4$. Bottom: multirate solutions at $T=0.65$.}
\label{fig:eg-burgers}
\end{figure}

For each mesh of \cite[Table~4.8]{Ern2022}, $N$ is chosen so that the multirate error for $m=2$ is comparable to that of RK(2,1;1) (\cref{tab:eg-burgers}). The errors for $m=2,3,4$ differ by at most 4.2\%, and the multirate and single-rate solutions by at most $1.2\times10^{-4}$, decreasing under refinement. The first-order finite volume scheme needs $1.0$ to $1.8$ times as many cells per direction as the matched $\mathbb{P}_1$ mesh has vertices. In all runs the mass residual is at most $2.9\times10^{-15}$ and the bound violation at most $3.3\times10^{-16}$, and $\mathcal{S}_{\mathrm{cell}}\le1.06$, since the solution varies over most of the domain and few cells have a low level. \Cref{fig:eg-burgers} shows the levels and the solution on the mesh matched to $401^2$.

\begin{table}[!htbp]
\centering
\caption{Burgers equation, relative $L^1$ errors at $T=0.65$ on $N^2$ cells, and the RK(2,1;1) error of \cite[Table~4.8]{Ern2022} on the matched $\mathbb{P}_1$ mesh.}
\label{tab:eg-burgers}
\small
\setlength{\tabcolsep}{3pt}
\begin{tabular}{rr|cccc|rc}
\toprule
$N$ & cells & $m=2$ & $m=3$ & $m=4$ & single-rate & $\mathbb{P}_1$ mesh & \cite{Ern2022} \\
\midrule
53   & 2\,809      & $6.49\times10^{-2}$ & $6.53\times10^{-2}$ & $6.65\times10^{-2}$ & $6.49\times10^{-2}$ & $51^2$  & $6.61\times10^{-2}$ \\
146  & 21\,316     & $3.21\times10^{-2}$ & $3.24\times10^{-2}$ & $3.32\times10^{-2}$ & $3.21\times10^{-2}$ & $101^2$ & $3.31\times10^{-2}$ \\
280  & 78\,400     & $2.06\times10^{-2}$ & $2.08\times10^{-2}$ & $2.14\times10^{-2}$ & $2.06\times10^{-2}$ & $201^2$ & $2.12\times10^{-2}$ \\
587  & 344\,569    & $1.23\times10^{-2}$ & $1.24\times10^{-2}$ & $1.28\times10^{-2}$ & $1.23\times10^{-2}$ & $401^2$ & $1.20\times10^{-2}$ \\
1421 & 2\,019\,241 & $5.95\times10^{-3}$ & $6.01\times10^{-3}$ & $6.20\times10^{-3}$ & $5.95\times10^{-3}$ & $801^2$ & $6.04\times10^{-3}$ \\
\bottomrule
\end{tabular}
\end{table}

\subsection{The full SPE10 model}
\label{subsec:numerics-spe10}

The next test uses the complete SPE10 Model~2 grid \cite{Christie2001}, $60\times220\times85$ cells of $20\times10\times2$~ft with the original porosity and permeability, of which the $27{,}579$ with zero porosity are removed, so $|\meshcells|=1{,}094{,}421$. As in the benchmark, a vertical injector at the centre injects $5{,}000$ bbl/day ($28{,}073$ ft$^3$/day), split between layers in proportion to $\sqrt{k_xk_y}$, and four vertical producers P1--P4 at the corners share a common bottom hole pressure, all open in every layer. A steady two-point pressure solve gives the velocity, with $13.7\%$, $22.4\%$, $23.0\%$ and $40.9\%$ of the flow to P1--P4. A passive tracer is transported for $1{,}360$ days, about half a pore volume, in $68$ macro steps of $\macrointerval=20$ days, for every base $m=2,\dots,10$.

\paragraph{Results} 

For the tracer and $m=2$, the levels range from $0$ to $\dyadicmaxlevel=12$ ($\stagesmaster=4096$ rows), with $79\%$ of the cells at level $0$, and a macro step needs $2.39\times10^6$ cell updates instead of $4.48\times10^9$ ($\mathcal{S}_{\mathrm{cell}}=1{,}879$). The mass residual stays below $1.3\times10^{-15}$ and the saturation in $[0,1]$. The tracer reaches a produced saturation of $0.01$ after $160$, $420$, $440$ and $620$ days at P4, P2, P3 and P1, with final values $0.32$, $0.46$, $0.51$ and $0.62$ at P1--P4. For every base these differ from $m=2$ by at most $2\times10^{-3}$ and the arrival times by at most one report interval of $20$ days, which tests the $21\%$ of cells above level $0$ that feed the produced stream (\cref{subsec:numerical-protocol}). The nonlinear problem of \cref{subsec:numerics-buckley-leverett} on the same model reaches $\dyadicmaxlevel=13$ ($\stagesmaster=8192$) with $4.15\times10^6$ updates against $8.97\times10^9$ ($\mathcal{S}_{\mathrm{cell}}=2{,}163$), and the water saturation stays in $[0,1]$ with a maximum of $0.999991$. Water arrives at the same times as the tracer except at P1 ($640$ days), with final produced saturations $0.46$, $0.56$, $0.63$ and $0.71$ at P1--P4, higher than for the tracer because the front travels as a shock.

\paragraph{Levels and tracer} 

\begin{figure}[!htbp]
\centering
\safeincludegraphics[width=\linewidth]{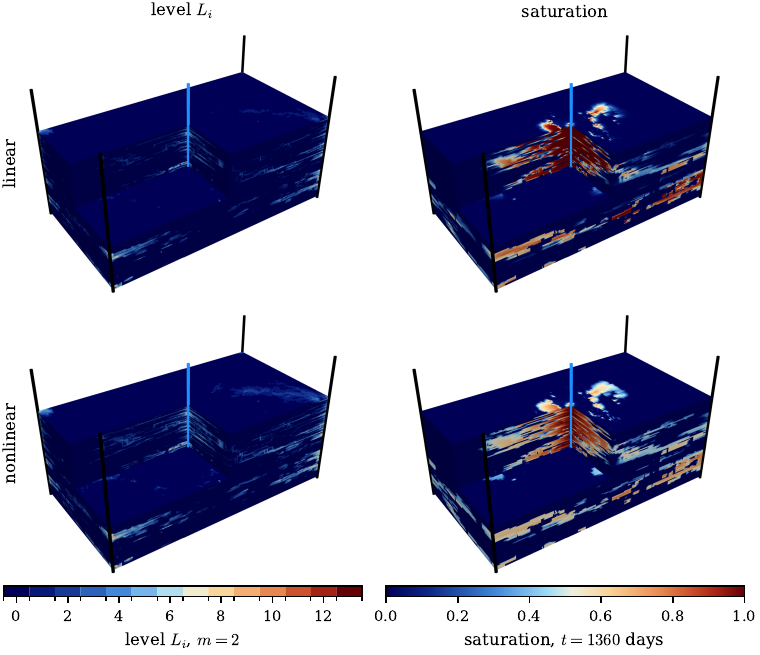}
\caption{Full SPE10 model, $m=2$: levels $\dyadiclevel{i}$ (left) and saturation at $t=1{,}360$ days (right) for the tracer (top) and two-phase (bottom) problems. Layers $1$--$42$ of the octant in front of the injector are removed (layer $1$ on top); injector blue, producers black; vertical scale exaggerated $5$ times.}
\label{fig:spe10-levels-tracer}
\end{figure}

\Cref{fig:spe10-levels-tracer} shows the levels and the final saturation for both problems. For the tracer $\dtlocalFE{i}$ is the pore volume of cell $i$ divided by the flow rate leaving it, so the levels reflect the residence time and indicate in advance where the tracer travels. The highest levels are at the wells, and away from them the levels follow the high-permeability channels of the Upper Ness formation (layers $36$--$85$), which holds $54\%$ of the pore volume but receives $66\%$ of the injected tracer. The $21\%$ of cells above level $0$ carry $55\%$ of the tracer and take $64\%$ of the cell updates of a macro step, so the work is concentrated where the transport takes place.

\Cref{tab:spe10-bases} lists the work and run times for each base and both problems, with $6$ CPU threads, faster than $12$ in all but one of the eighteen runs. The work increases with $m$, since each cell's number of substeps is $\macrointerval/\dtlocalFE{i}$ rounded up to a power of $m$. The number of rows is the stiffness contrast $R=\max_i\macrointerval/(\mathrm{CFL}\cdot\dtlocalFE{i})$, about $3239$ for the tracer and twice that for the two-phase problem, rounded up to a power of $m$, and is not monotone in $m$. The times of both codes and problems are reproduced to within $18\%$ by a model with one cost per MRBT row (its two synchronizations) and one per cell update: $13.3~\mu$s and $57$~ns on the CPU, $3.6~\mu$s and $8.8$~ns on the GPU, which is $4.2$ to $6.0$ times faster. After a macro step the codes differ by at most $4.2\times10^{-6}$ and $4.4\times10^{-4}$, the precision of the GPU code. Hence the bases with $\stagesmaster=4096$ ($m=2,4,8$) are faster than their neighbours, and $m=2$, with the fewest rows and the smallest rounding, is fastest with both codes.

\begin{table}[!htbp]
\centering
\footnotesize
\caption{Full SPE10 model, $\macrointerval=20$ days, for each base $m$: deepest level, MRBT rows, cell updates per macro step in millions, their ratio to the unrounded count $\sum_i\max(1,\macrointerval/(\mathrm{CFL}\cdot\dtlocalFE{i}))$, and time per macro step of the CPU ($6$ threads) and GPU codes.}
\label{tab:spe10-bases}
\renewcommand{\arraystretch}{0.96}
\setlength{\tabcolsep}{2pt}
\begin{tabular}{r rrrrrr rrrrrr}
\toprule
 & \multicolumn{6}{c}{linear (tracer)} & \multicolumn{6}{c}{nonlinear (Buckley--Leverett)} \\
\cmidrule(lr){2-7}\cmidrule(lr){8-13}
$m$ & $\dyadicmaxlevel$ & $\stagesmaster$ & upd.\ [$10^6$] & round. & CPU [s] & GPU [s]
    & $\dyadicmaxlevel$ & $\stagesmaster$ & upd.\ [$10^6$] & round. & CPU [s] & GPU [s] \\
\midrule
 2 & 12 & $4{,}096$ & 2.39 & 1.25 & 0.184 & 0.0397 & 13 & $8{,}192$ & 4.15 & 1.34 & 0.408 & 0.0797 \\
 3 & 8 & $6{,}561$ & 2.80 & 1.46 & 0.232 & 0.0502 & 9 & $19{,}683$ & 5.07 & 1.64 & 0.595 & 0.1267 \\
 4 & 6 & $4{,}096$ & 3.18 & 1.66 & 0.209 & 0.0430 & 7 & $16{,}384$ & 5.89 & 1.90 & 0.590 & 0.1184 \\
 5 & 6 & $15{,}625$ & 3.55 & 1.86 & 0.385 & 0.0927 & 6 & $15{,}625$ & 6.64 & 2.14 & 0.633 & 0.1201 \\
 6 & 5 & $7{,}776$ & 3.88 & 2.03 & 0.305 & 0.0588 & 5 & $7{,}776$ & 7.34 & 2.37 & 0.551 & 0.0955 \\
 7 & 5 & $16{,}807$ & 4.25 & 2.22 & 0.430 & 0.0965 & 5 & $16{,}807$ & 8.09 & 2.61 & 0.726 & 0.1316 \\
 8 & 4 & $4{,}096$ & 4.55 & 2.38 & 0.270 & 0.0507 & 5 & $32{,}768$ & 8.83 & 2.85 & 0.934 & 0.1877 \\
 9 & 4 & $6{,}561$ & 4.85 & 2.54 & 0.324 & 0.0650 & 5 & $59{,}049$ & 9.58 & 3.09 & 1.317 & 0.2926 \\
10 & 4 & $10{,}000$ & 5.17 & 2.70 & 0.394 & 0.0846 & 4 & $10{,}000$ & 10.21 & 3.29 & 0.688 & 0.1154 \\
\bottomrule
\end{tabular}
\end{table}

\begin{figure}[t]
\centering
\safeincludegraphics[width=1.0\linewidth,trim=0 170 0 0,clip]{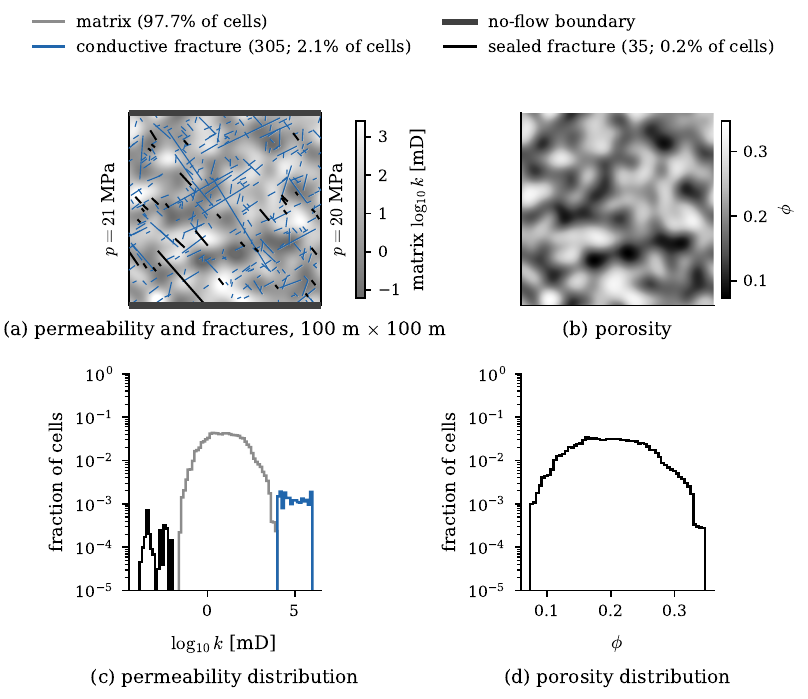}
\caption{Fractured medium, $100\times100$~m, $1000\times1000$ cells. (a) Matrix permeability with the $305$ conductive (blue) and $35$ sealed (black) fractures. (b) Porosity.}
\label{fig:fractured-geometry}
\end{figure}

\begin{figure}[t]
\centering
\safeincludegraphics[width=1.0\linewidth]{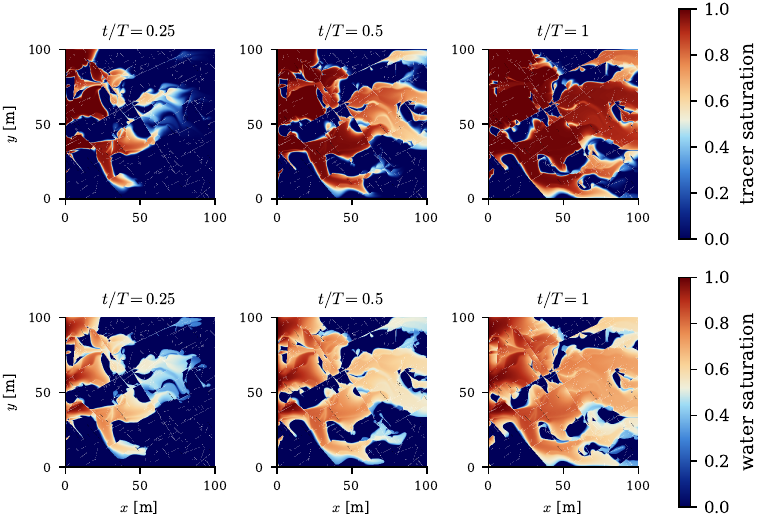}
\caption{Fractured medium, $m=2$: tracer saturation (top) and water saturation (bottom) at $t/T=\tfrac14,\tfrac12,1$. Conductive fractures are outlined in white and sealed fractures in black.}
\label{fig:fractured-solution}
\end{figure}

\subsection{A fractured medium}
\label{subsec:numerics-fractured}

The last problem combines a heterogeneous matrix with a network of thin fractures (\cref{fig:fractured-geometry}) on a $100\times100\times1$~m domain with $1000\times1000$ cells. The log matrix permeability is a correlated Gaussian field $z$ (standard deviation $1$, correlation length $4$~m, geometric mean $10$~mD), and $\cellporosity{}=0.2+0.05\,z$ restricted to $[0.05,0.35]$. The $340$ straight fractures form three sets of $160$, $120$ and $60$ with mean orientations $30^\circ$, $-50^\circ$ and $80^\circ$ ($\pm10^\circ$), uniform centres and lengths $p(\ell)\propto\ell^{-2.5}$ in $[2,60]$~m; each occupies the cells it crosses and keeps the matrix porosity. The $305$ conductive fractures, on $2.1\%$ of the cells, have $10$ to $1000$~D, uniform in $\log_{10}k$; $35$ of the second set, on $0.24\%$ of the cells, are sealed at $10^{-4}$ to $10^{-2}$~mD even where they cross a conductive one, so the permeability spans ten orders of magnitude. The velocity follows from a steady two-point pressure solve with $21$ and $20$~MPa on the left and right boundaries, closed top and bottom, and $\mu_w=1$~mPa\,s; inflow and outflow are treated as in \cref{subsec:numerical-protocol}. A tracer and, with the fractional flow of \cref{subsec:numerics-buckley-leverett}, water are transported into a medium free of injected fluid until one pore volume is injected, $T=1{,}033$ days, in $50$ macro steps of $\macrointerval\approx20.7$ days ($\mathrm{CFL}=0.9$).

\paragraph{Results} 
For $m=2$ the levels reach $\dyadicmaxlevel=14$ for the tracer and $15$ for the two-phase problem ($\stagesmaster=16{,}384$ and $32{,}768$). In contrast to SPE10, they are spread over the whole domain: for the tracer, $52\%$ of the cells lie on levels $0$ to $3$, and levels $10$ to $14$ occupy $0.75\%$, on and beside the conductive fractures. The two problems need $5.2\times10^7$ and $1.1\times10^8$ cell updates per macro step, $\mathcal{S}_{\mathrm{cell}}=318$ and $307$, $\mathcal{S}_{\mathrm{flux}}=250$ and $241$, with mass residual below $5.1\times10^{-15}$ and $4.9\times10^{-16}$. The water saturation stays in $[0,1]$; the tracer violates its bounds by at most $5.0\times10^{-9}$, due to the divergence defect of the computed velocity, $3.4\times10^{-6}$ relative to the outflow of a cell, whereas \cref{thm:multirate-ssp-hold} assumes well consistency. In \cref{fig:fractured-solution} the injected fluid reaches the right boundary first through the connected conductive fractures, whereas regions enclosed by sealed fractures and low-permeability matrix are unswept at $t=T$. For every base the GPU code is $3.1$ to $6.2$ (tracer) and $4.3$ to $7.1$ (two-phase) times faster per macro step, and $m=2$ is fastest with both codes.

\FloatBarrier
\section{Conclusion}
\label{sec:conclusion}

Conservative local time stepping on a graph is an explicit block Runge Kutta method. The $\GMRK$ macro step is a closed-form map whose coefficients are indexed by cell and face and depend only on the levels. For $m=2$, we get that this method coincides with $\mathsf{ACTI}$. The two cells of a face share its weights, which is necessary among flux form methods for arbitrary stage fluxes (\cref{thm:conservation-iff}), so mass is conserved for every distribution of levels. Additionally, the discrete maximum principle holds for every base under the local forward Euler limit of each cell. The algebraic form agrees with the implementation to machine precision, the level-sorted update lists remove run time decisions, and on SPE10 $\GMRK$ needs three orders of magnitude fewer cell updates than a single rate method, a count of operations and not a measured time (\cref{subsec:numerical-protocol}).

The method is first order in space and time, and second order is unavailable while every cell holds its state between its active rows. For a face whose coarser cell performs no update inside the macro step, the GARK coupling condition fails for every choice of weights (\cref{rem:gark-second-order}). Embedding an internal Runge Kutta method in the MRBT rows requires abscissae that are multiples of $1/m$ but not that $m$ equal its number of stages, and bound preservation without limiting requires a positive SSP coefficient. As in \cite{Ern2022}, higher order multirate stages governed by GARK order conditions \cite{SanduGunther2015,GuntherSandu2016} could be limited towards the bound-preserving $\GMRK$ stage, with conservation retained for fluxes shared by both cells of a face. Extensions to nonlinearly partitioned IMEX schemes \cite{BuvoliTranSouthworth2026} are in progress.

\section*{Reproducibility of computational results}
The tables, figures and quantities of \cref{sec:numerics} are reproduced by the Docker image archived in~\cite{docker}, which holds the source code, one script per subsection and fixed dependency versions; a single \texttt{docker run} reproduces \cref{sec:numerics} in about one hour on ten CPU cores, downloading the SPE10 data on first use. Levels, work ratios, mass residuals, bounds and errors are machine independent up to rounding and the tolerance of the pressure solves; the reported times depend on the hardware, and the GPU times, which need the Metal backend, come from the same scripts outside the container. The image is under CC BY 4.0 and the code under MIT, both following the FAIR principles for research software~\cite{Barker2022}.

\section*{Acknowledgments}
The authors thank the FC-MAELSTROM project and the Industrial Affiliates Program for Reservoir Simulation Research (SUETRI-B) for their financial support.

\begingroup
\let\oldlist\list
\def\list#1#2{\oldlist{#1}{#2\setlength{\itemsep}{-2pt plus 0.5pt}\setlength{\parsep}{0pt}}}
\bibliographystyle{siamplain}
\bibliography{references}
\endgroup

\end{document}